\documentclass[11pt,reqno]{amsart}
\usepackage[T1]{fontenc}
\usepackage{lmodern,amssymb,mathtools,booktabs,graphicx}
\usepackage[letterpaper,left=1.19in,right=1.19in,top=1.12in,bottom=1.08in,headsep=18pt]{geometry}
\usepackage[protrusion=true,expansion=false]{microtype}
\usepackage{xcolor}
\definecolor{link}{HTML}{17556A}
\usepackage[unicode,colorlinks=true,allcolors=link,bookmarksnumbered=true,
pdfauthor={Haibin Hang},pdftitle={Peripheral fixed points and calibrated triangulations in Teichmuller TQFT}]{hyperref}
\newtheorem{thm}{Theorem}[section]
\newtheorem{prop}[thm]{Proposition}
\newtheorem{lem}[thm]{Lemma}
\newtheorem{cor}[thm]{Corollary}
\theoremstyle{definition}

\newtheorem{rem}[thm]{Remark}

\numberwithin{equation}{section}
\newcommand{\R}{\mathbb R}
\newcommand{\C}{\mathbb C}
\newcommand{\Z}{\mathbb Z}
\newcommand{\Q}{\mathbb Q}
\newcommand{\T}{\mathbb T}
\newcommand{\HH}{\mathbb H}
\newcommand{\ii}{\mathrm i}
\newcommand{\dd}{\mathrm d}
\newcommand{\eps}{\epsilon}
\newcommand{\bu}{\mathsf b}
\newcommand{\cb}{c_{\bu}}
\newcommand{\Ph}{\Phi_{\bu}}
\newcommand{\J}{\mathcal J}

\newcommand{\CalR}{\mathcal R}
\newcommand{\A}{\mathcal A}
\newcommand{\Sch}{\mathcal S}
\newcommand{\Ga}{G_0}
\newcommand{\al}{\alpha}
\newcommand{\ac}{\alpha^{\mathrm c}}
\newcommand{\astt}{\alpha_*}
\newcommand{\ttop}{^{\mathsf T}}
\newcommand{\one}{\mathbf 1}

\newcommand{\diag}{\operatorname{diag}}
\newcommand{\Vol}{\operatorname{Vol}}
\newcommand{\Li}{\operatorname{Li}_2}
\newcommand{\Log}{\operatorname{Log}}
\newcommand{\sign}{\operatorname{sign}}
\newcommand{\Homeo}{\operatorname{Homeo}}
\newcommand{\Real}{\operatorname{Re}}
\newcommand{\Imag}{\operatorname{Im}}
\newcommand{\ddet}{\lvert\det B\rvert}
\newcommand{\Arx}[1]{\href{https://arxiv.org/abs/#1}{arXiv:#1}}
\allowdisplaybreaks[1]
\title[Peripheral fixed points and calibrated triangulations]{Peripheral fixed points and calibrated\\ triangulations in Teichm\"uller TQFT}
\author{Haibin Hang}
\email{haibin.hang312@gmail.com}
\date{December 13, 2026 \enspace$\cdot$\enspace Research draft}
\subjclass[2020]{57K16, 57K10, 57K32, 57M07}
\keywords{Teichm\"uller TQFT, hyperbolic knot, peripheral subgroup,
Epstein--Penner decomposition, quantum dilogarithm, volume conjecture}
\begin{document}
\begin{abstract}
Let \(K\) be a hyperbolic knot in the three-sphere. Suppose that its
group acts by increasing homeomorphisms of the line and that the full peripheral subgroup
fixes a point moved by the group. We construct an ordered geometric
triangulation of the exterior and a one-vertex H-triangulation of the knot
for which a single exterior function computes both the partition integral
and the normalized filling limit. The function at zero recovers the
hyperbolic volume. The construction resolves coincident meridional traces
on the Ford spine. A finite kernel calculation on tori fixes the integral
measure, and a real quadratic form fixes the Fresnel phase. At fixed
quantum parameter the gauge-corrected residue has an error bounded by
the edge-weight error, uniformly in the relative rates of degeneration.
A positive real zero of the Alexander polynomial suffices.
We also treat \(5_2\) and the pretzels \(P(3,-3,2n)\), which have no
such zero. The comparison concerns a constructed pair, leaving
independence of the exterior triangulation open.
\end{abstract}
\maketitle

\section{A common exterior function}\label{sec:intro}

The volume conjecture of Andersen and Kashaev \cite[Conjecture~1]{AK}
links two versions of a state integral. One uses an ideal triangulation of
a knot exterior. The other uses a triangulation of the filled manifold
in which the knot is a single edge. A difficulty in comparing the two
integrals is that a Fourier coordinate on the cusp has a scale and a
phase. Even an identification of the underlying Lagrangian subspaces
leaves both constants to be determined.

We construct a pair for which the comparison can be made in the
original face variables. The input is a condition on the action of the
knot group. The output includes an actual meridional filling, a common
complex normalization, and a volume limit. An essential point is that
the exterior function is defined before making any choice of filling.

\subsection{Statement}
Let \(M=S^3\setminus\operatorname{int}\nu K\) be the compact exterior,
\(T=\partial M\), \(G=\pi_1(M)\), and
\(P=\langle m,\ell\rangle\) the full peripheral subgroup. Here \(m\)
is a primitive meridian and \(\ell\) the preferred longitude. We use
\(\Vol(M)\) for the volume of the complete interior. Our group hypothesis is
\begin{equation*}\label{eq:fp}
 \rho:G\longrightarrow\Homeo_+(\R),\qquad
 \rho(P)a=\{a\},\qquad \rho(G)a\ne\{a\}
 \quad\text{for some }a\in\R .
 \tag{PF}
\end{equation*}
Faithfulness is immaterial. The point must be fixed by the entire
peripheral subgroup, and the condition on its orbit excludes a constant
height on the cusps.

An \emph{ordered} triangulation has a vertex order in each abstract
tetrahedron preserved by every face pairing. Self-identifications of
simplices are allowed. A positive shape assigns a positive angle to each
opposite-edge pair, with sum \(\pi\) in each tetrahedron. Its edge weight
\(\omega(e)\) is the sum of angles at all preimages of \(e\), with
multiplicity. Write \(\A_X\) for the positive shapes on an ideal
triangulation \(X\) with all weights \(2\pi\). For a geometric \(X\),
\(\ac\) denotes the angles of its complete realization. A one-vertex
H-triangulation \(Y\) of \((S^3,K)\) has a distinguished loop edge
representing \(K\). Set \(\tau(K)=0\) and \(\tau(e)=2\pi\) otherwise.

We use the zero-level face partition function \(Z_\hbar\) of
\cite{AK,AKnew}, with \(\hbar=(\bu+\bu^{-1})^{-2}>0\) on the physical
branch specified in Section~\ref{sec:faces}. Put
\begin{equation}\label{eq:reg}
 \CalR_\hbar(u)=\Ph\!\left(\frac{\pi-u}{2\pi\ii\sqrt\hbar}\right),
 \qquad \beta=2\pi\sqrt\hbar .
\end{equation}
We call a pair \emph{calibrated} when it has the geometric and analytic
properties below. The word residue refers to the normalized limit in
\eqref{eq:res}, including its phase.

\begin{thm}[Existence of a calibrated pair]\label{th:main}
Let \(K\subset S^3\) be hyperbolic and satisfy \eqref{eq:fp}. Its
Epstein--Penner decomposition admits an ordered subdivision \(X\) into
strictly positive geometric ideal tetrahedra, using only the original
vertices. For each such ordered geometric subdivision there is an
ordered one-vertex H-triangulation \(Y\) which crushes along the knot
edge to the marked \(X\). There is a nonnegative target shape \(\astt\)
on \(Y\) of weights \(\tau\), equal to \(\ac\) on the surviving
tetrahedra. Each added tetrahedron has exactly one zero angle type,
the type containing the knot edge.

There is a smooth function \(\J_X:\R_{>0}\times\R\to\C\), Schwartz in
its second variable, defined from \(X\) by \eqref{eq:Jdef}, and a real
polynomial \(\varphi_Y\) of degree at most two in the angles, given by
\eqref{eq:phi}. For every fixed \(\hbar>0\),
\begin{align}
 Z_\hbar(X,\ac)&=\int_{\R}\J_X(\hbar,x)\,\dd x ,
                                      \label{eq:exterior}\\
 e^{-\ii\varphi_Y(\al)/\hbar}\CalR_\hbar(\omega_Y(K))Z_\hbar(Y,\al)
   &=e^{-\ii\pi/12}\J_X(\hbar,0)
      + O_{\hbar,Y,\astt}(\|\omega_Y-\tau\|).
                                      \label{eq:res}
\end{align}
The estimate holds as \(\omega_Y=\omega_Y(\al)\to\tau\) through
\emph{all} positive shapes on \(Y\). Finally,
\begin{equation}\label{eq:vol}
 \lim_{\hbar\downarrow0}2\pi\hbar\log|\J_X(\hbar,0)|=-\Vol(M).
\end{equation}
In particular \(\J_X(\hbar,0)\ne0\) for all sufficiently small positive
\(\hbar\). Once an ordered geometric subdivision as above is given,
the rest of the theorem holds without \eqref{eq:fp}.
\end{thm}

The target is approachable from positive shapes. The estimate makes no
uniformity assertion for simultaneous limits in the weights and in
\(\hbar\). For \(\al\to\astt\) one may put the limiting phase on the right,
as in \eqref{eq:shapelimit}. If only weights are
specified, Section~\ref{sec:gauge} shows why the phase in the limit matters.

\begin{cor}[Alexander roots and nonaffine examples]\label{cor:examples}
The theorem applies whenever \(\Delta_K\) has a positive real zero of
any multiplicity. It also applies to \(5_2\) and to the hyperbolic pretzel
knots \(P(3,-3,2n)\), \(n\in\Z\setminus\{0\}\), including \(8_{20}\).
These latter examples have no positive real Alexander zero.
\end{cor}

Let \(\mu(\al),\lambda(\al)\) be the unhalved angular holonomies along
\(m,\ell\), vanishing at \(\ac\), with signs fixed in
Section~\ref{sec:lattice}. Denote the open interval \(\mu(\A_X)\) by \(I\).

\begin{cor}[The shifted contour]\label{cor:shift}
For this \(X\) the function
\(\mathfrak J_X(\hbar,w)=\beta^{-1}\J_X(\hbar,w/\beta)\)
extends holomorphically in \(w\) to \(\R+\ii I\).
For every \(\al\in\A_X\) and every \(\hbar>0\),
\begin{equation}\label{eq:wong}
 |Z_\hbar(X,\al)|=\left|\int_{\R+\ii\mu(\al)}
 \mathfrak J_X(\hbar,w)e^{w\lambda(\al)/(4\pi\hbar)}\,\dd w\right|.
\end{equation}
Its value at zero satisfies \eqref{eq:vol} with \(\mathfrak J_X\) in
place of \(\J_X\). Thus \cite[Conjecture~1.13]{Wong} holds for these knots.
\end{cor}

\subsection{Quantifiers and prior work}
In the setting of knots in \(S^3\), the order of choices in
\cite[Conjecture~1]{AK} is one function \(J_K\) followed by
\emph{every} fully balanced ideal triangulation and \emph{every}
one-vertex H-triangulation. Our order of choices is
\[
 K\text{ satisfying \eqref{eq:fp}}
 \ \longrightarrow\ X\ \longrightarrow\ \J_X
 \quad\text{and a compatible }Y .
\]
We make no claim that the functions from two exteriors agree. On the
chosen \(X\), \eqref{eq:exterior} is a real-axis formula at completeness.
For general angles we prove a complex shifted-contour identity, with
a sufficient condition for moving it to the real axis. On the filling
side we impose a single zero type per added tetrahedron and display the
gauge correction inside the edge-weight limit. Arbitrary H-triangulations
can have other degeneracies. Equation~\eqref{eq:wong} is an existence
statement for the exterior alone. Its formulation does not require a
filling identity.

The order argument uses the relative Burns--Hale principle of
Antol\'in, Dicks and \v{S}uni\'c \cite{ADS}. Hall
\cite[Proposition~2.16]{Hall} relates cusp orders to branchings.
We include the relative character argument needed to pass from a
nonconstant orbit to an order on the cusps themselves. The geometric
construction uses Epstein--Penner duality \cite{EP,GS} and pulling
subdivisions \cite{LST}.

For hyperbolic twist knots, Ben Aribi, Gu\'eritaud and
Piguet-Nakazawa \cite{BGP} constructed geometric ideal triangulations
and H-triangulations and evaluated their partition functions. This
includes \(5_2\). Ben Aribi and Wong \cite{BW} developed the asymptotics
of Jones functions for FAMED geometric triangulations. See also the
computational results in \cite{BAGW} and the generalized FAMED setting
of \cite{Wong}. Our use of \(5_2\) illustrates the group hypothesis.
The aim here is to construct both triangulations from a peripheral
action and to compare their complex normalizations.

Kambampati \cite[Theorems~1.3--1.5]{Kamb} proves integral face--edge
duality and a determinant relation with the unhalved preferred longitude.
The matrix \(B\) used below ends instead in the meridian, and \(D_X\)
includes its Fourier variable. Thus the identity
\(|\det D_X|=|\det B|\) concerns a different pair of matrices.
It gives the measure in the same coordinates that compute the Fresnel
phase. Our treatment of the volume limit includes the quantum
dilogarithm estimates on the entire integration plane
\cite{WongKLV}.

\subsection{Proof outline}
Sections~\ref{sec:order} and \ref{sec:ford} construct the pair.
Sections~\ref{sec:faces}--\ref{sec:exterior} normalize the exterior.
Section~\ref{sec:fill} identifies the surviving filling parameter by
intersection with the actual meridional disk. Sections~\ref{sec:poles}
and \ref{sec:gauge} give the uniform residue estimate.
Sections~\ref{sec:contour} and \ref{sec:saddle} prove the contour
identity and the nonvanishing asymptotic.

\section{From a peripheral fixed point to an ordered exterior}\label{sec:order}

\subsection{A character in an infinite cover}
All Betti numbers in this subsection are rational. For a connected
noncompact orientable three-manifold \(W\) with boundary, the map
\begin{equation}\label{eq:indep}
 H_2(\partial W;\Q)\longrightarrow H_2(W;\Q)
\end{equation}
is injective. Indeed \(H_3(W,\partial W;\Q)\cong H^0_c(W;\Q)=0\).
In particular, compact boundary components give independent classes.

\begin{lem}\label{lem:character}
If \(P<H\le G\), \(H\) is finitely generated and \([G:H]=\infty\), then
\(b_1(H)\ge3\). There is a surjection \(H\to\Z\) killing \(P\).
\end{lem}
\begin{proof}
The group \(H\) is non-elementary, since it contains \(P\) and an element
moving its parabolic fixed point. Every abelian subgroup has infinite
index in \(H\). In the cover \(W\) of the compact exterior corresponding
to \(H\), a lift of \(T\) is a torus with group \(P\). Thus \(b_2(W)\ge1\)
by \eqref{eq:indep}. Take a compact core \(C\) of \(\HH^3/H\) homotopy
equivalent to it \cite{Scott,Core}. In particular \(C\) and its covers
are aspherical, and \(\partial C\ne\varnothing\).

Let \(B\subset\partial C\) be a sphere or torus and let \(A\) be the
image of its fundamental group. The cover \(C_A\) is noncompact and has
a boundary lift homeomorphic to \(B\). Hence \(H_2(C_A;\Q)\ne0\).
Since \(C_A\) is a \(K(A,1)\), the torsion-free abelian group \(A\)
has rank two. This excludes spheres and proves injectivity for every
torus component.

A rank-two abelian subgroup of \(H\) has finite index in a maximal
rank-two parabolic subgroup \(Q_0\) of \(H\). Indeed, the centralizer
of a loxodromic element here is cyclic, and commuting parabolics have
the same fixed point. Such \(Q_0\)'s correspond to torus ends of \(W\).
Two distinct torus components of \(\partial C\) cannot yield conjugate
maximal subgroups. Otherwise both would have compact lifts in
\(C_{Q_0}\) by suitable choices of paths. Their classes would be
independent by \eqref{eq:indep}, whereas \(b_2(Q_0)=1\).

It follows that the tori of \(\partial C\) represent nonzero multiples
of distinct torus classes of \(W\). In fact the map of each torus to
\(W\) factors up to homotopy through the corresponding torus of the
truncation, with absolute degree the subgroup index in \(Q_0\).
If all components were tori, their oriented sum would vanish in
\(H_2(C;\Q)\) and have nonzero image in \(H_2(W;\Q)\).
Consequently \(\chi(C)=\chi(\partial C)/2\le-1\). We obtain
\(b_1(H)=1+b_2(C)-\chi(C)\ge3\). The image of \(H_1(P;\Q)\) has
dimension at most two. Scale a nonzero rational character annihilating
it to a primitive integral one.
\end{proof}

\begin{prop}\label{pr:pull}
Under \eqref{eq:fp} the orbit \(G/P\) of lifted cusps has a \(G\)-invariant
linear order. There is a compatible ordered geometric subdivision of
the Epstein--Penner decomposition.
\end{prop}
\begin{proof}
Let \(S\) be the stabilizer of \(a\). The orbit \(G/S\) is ordered and
infinite, since increasing permutations of a finite chain are trivial.
We give the finite-sign argument for ordering \(S/P\), a form of the
relative criterion of \cite[Theorem~5]{ADS}.

Given a nonempty finite set \(E\subset S\setminus P\), apply
Lemma~\ref{lem:character} to \(\langle P,E\rangle\). Choose signs making
every nonzero character value on the signed elements positive. Repeat
with the smaller set of elements of value zero. No nonempty product
of signed elements can lie in \(P\). The first character detecting a
factor is defined on all the factors and is positive on their product.
Compactness of \(\{\pm1\}^{S\setminus P}\) now gives signs on the full
set avoiding every forbidden finite product. The semigroup \(U\)
generated by the signed elements avoids \(P\) and contains exactly one
of \(s,s^{-1}\) for \(s\notin P\). For \(s\in U\) and \(p\in P\),
membership of \((ps)^{-1}\) or \((sp)^{-1}\) in \(U\) would give a
product in \(P\). Thus \(PUP=U\). The rule \(sP<tP\) if
\(s^{-1}t\in U\) is an invariant order. If \(S=P\), the fiber is a point.
Transport the fiber order by left multiplication and compare fibers
first in \(G/S\). This refines \(gP\mapsto\rho(g)a\).

In the Klein model, triangulate each lifted convex canonical cell by
coning from its least vertex to the triangulated facets missing that
vertex, using the same rule recursively. On a facet containing the
least vertex the restriction is the fan from that vertex. Thus both
sides of every face give its own pulling subdivision. Each cone point
lies strictly off the supporting plane of its base, so the tetrahedra have
positive volume. Equivariance gives the required quotient, with face
pairings preserving the vertex orders.
\end{proof}

\subsection{Applications to knot groups}
\begin{proof}[Proof of Corollary~\ref{cor:examples}, assuming Theorem~\ref{th:main}]
First consider the positive affine group of the line. Put \(A=G'/G''\)
with \(z\) acting by conjugation by \(m\). A square Seifert presentation
of the Alexander module has determinant \(\Delta_K(z)\) up to a unit
\cite[Chapter~8]{BZ}. At a positive real zero \(t\), a nonzero linear
functional on the specialized cokernel gives an additive \(L:A\to\R\)
with \(L(zu)=tL(u)\). In \(G=G'\rtimes\langle m\rangle\) set
\[
 \rho(km^j)(x)=t^j x+L([k]).
\]
The covariance of \(L\) gives the group law. Since
\(\Delta_K(1)=\pm1\), the meridian has the unique fixed point zero.
The whole of \(P\) preserves it, and a nonzero translation moves it.
No multiplicity assumption enters. Conversely, the slope of an
increasing affine action factors through the abelianization. Slope one
on the meridian would make the action by translations and then trivial
under \eqref{eq:fp}. Otherwise, centering the meridian at zero and
restricting to \(G'\) gives just such a nonzero \(L\). Thus the positive
zero condition characterizes the affine construction.

We give two other actions. An orientation-preserving real projective
transformation with a fixed point on the circle has a unique lift to
the line with a fixed point. It fixes all lifts of all its fixed points,
as is seen on the interval between consecutive translates of one fixed
point. Conjugation carries these distinguished lifts to distinguished
lifts, including under a decreasing conjugacy.

\smallskip\noindent
\emph{The knot \(5_2\).}
Use the two-bridge presentation \(S(7,3)\), up to mirror image, in the
convention of \cite[Section~2]{JT}. Thus \(wx=yw\), where
\(w=xyx^{-1}y^{-1}xy\), \(m=x\) and \(\ell=x^{-4}w^*w\) with
\(w^*\) the reverse word. The abelianized Fox derivative in \(x\)
of \(wxw^{-1}y^{-1}\) is \((1-z)(2-z)+z^2=2z^2-3z+2\).
Set
\[
 H=2^{-1/2}\begin{pmatrix}1&1\\1&-1\end{pmatrix},
 \qquad U_s=\diag(s,s^{-1}),\qquad V_s=HU_sH,\qquad s>1 .
\]
The matrix \(H w(U_s,V_s)\) is symmetric, by reversing its alternating
product of \(H\)'s and powers of \(U_s\). With \(r=s^2\), its lower left
entry multiplied by \(2^{7/2}s^6\) is
\[
 -r^6+4r^5+r^4+r^2+4r-1 .
\]
The values at \(4,5\) are \(287,-2456\). At a root between them the
matrix is diagonal and commutes with \(U_s\). This gives the relation.
It holds for the distinguished lifts as well, by conjugacy. Write
\(W=w(\widetilde U_s,\widetilde V_s)\). A decreasing lift of \(H\)
is an involution and exchanges the two lifts. Hence
\(\widetilde H W\) commutes with \(\widetilde U_s\) and has a unique
fixed point. Its square is \(w^*(\widetilde U_s,\widetilde V_s)W\).
The point is therefore fixed by both peripheral elements. The axes and
the diagonals in \(\R^2\) give disjoint projective fixed sets for
\(U_s,V_s\), so this point is moved by \(\widetilde V_s\).

\smallskip\noindent
\emph{The pretzels \(P(3,-3,2n)\).}
Here \(n\ne0\). In the numerator closure of the three vertical twist
tangles \(1/3,-1/3,1/(2n)\), the first two are mirror tangles, the
first has trefoil denominator closure, and the last has trivial
numerator closure and connects the two ends on each side. The symmetric
union construction of Kitano--Nakae \cite[Theorem~1.1 and Table~1]{KN}
gives a surjection to the trefoil group sending the meridian to a
meridian and the preferred longitude to the identity. It also gives
\(\Delta_K(z)\doteq(z^2-z+1)^2\), where \(\doteq\) allows Laurent units.
These knots are nontrivial and hyperbolic by
\cite[Theorems~2.2 and~2.4]{KL}. The case \(n=1\) is \(8_{20}\)
up to mirror image \cite[Table~1]{KN}.

For the trefoil relation \(uvu=vuv\) take the projective classes of
\[
 U=\begin{pmatrix}1&1\\0&1\end{pmatrix},
 \qquad V=\begin{pmatrix}1&0\\-1&1\end{pmatrix}.
\]
The relation says that \(uv\) conjugates \(u\) to \(v\), so it holds
for the distinguished lifts. A fixed point of the first lift is moved
by the second. Pull back the action by the surjection. The longitude
of the source acts trivially, proving \eqref{eq:fp}.
\end{proof}
% End of the group argument.

\section{Filling along the marked meridian}\label{sec:ford}

Fix an ordered strictly geometric subdivision \(X\) as in
Theorem~\ref{th:main}. We first work on the spine dual to the
\emph{unsubdivided} canonical cells. A page will mean a closed
polygonal face of the lifted spine, considered with its abstract
boundary when we pass to the quotient. A side of a page refers to one
of its two incident horoballs.

\begin{prop}\label{pr:ford}
There is a filling \(Y\) with the topological and angle properties in
Theorem~\ref{th:main}. Each added tetrahedron has one occurrence of the
knot edge or two opposite occurrences. The tetrahedra with one occurrence
form finite chains between old face slots. The pieces over an old edge
are described by a disk cut by chords, a path, or a point.
\end{prop}

\subsection{The two charts on a page}
Take disjoint lifts of a small cusp neighborhood. The locus of points
with at least two nearest horoballs is the Ford spine \(P_F\), dual to
the Epstein--Penner cells \cite{EP,GS}. The first cut point on each
outward normal gives a map \(\kappa:T\to P_F\). The truncated exterior
is its mapping cylinder. Put one horoball at infinity with boundary
height \(H_0\) and denote the finite horoballs by their base points
\(v\in\C\) and diameters \(d_v\). The cut height over \(x\) satisfies
\[
 z^2=\max_v\{H_0d_v-|x-v|^2\}.
\]
This follows by comparing the distances
\(\log(H_0/z)\) and \(\log((|x-v|^2+z^2)/(d_vz))\).
The maximum is positive everywhere, since distance to the nearest
horoball is bounded on the compact truncated quotient. The regions of
maximality are convex polygons in a locally finite periodic power diagram.
In the other chart on the page for \(v\), the horizontal coordinate is
\[
 x'=w_0+\frac{A\overline{x-v}}{|x-v|^2+z^2}
    =w_0+\frac{A\overline{x-v}}{H_0d_v},\qquad A\ne0 .
\]
Thus the two charts differ by an affine orientation-reversing similarity.
In particular both see straight chords and the same unsigned angles.
An open page has trivial stabilizer. An element interchanging the two
ends of the dual edge would have order two, and a nontrivial element of
one cusp stabilizer cannot fix the other end.

\subsection{Separating coincident traces}
Write \(T=\R^2/\Lambda\) in horospherical coordinates. Use the real
linear height \(h\) with \(h(m)=0\), \(h(\ell)=1\), interpreting slopes
as translation vectors. Each fiber \(\gamma_c\) of \(h\bmod1\) is an
embedded primitive meridian. A lift of its trace on a page consists of
parallel chords from each side. Chords from the two sides may coincide
for an entire interval of levels.

\begin{lem}\label{lem:separate}
A meridian can be isotoped to a polygonal curve whose trace avoids the
vertices of \(P_F\), meets its edges one crossing at a time, and has only
transverse double points in open pages. The chords at every double point
have nonparallel directions before the isotopy. At each edge passage the
incoming and outgoing reference directions, viewed from the incident
cusp sector, form a straight line transverse to that edge.
\end{lem}
\begin{proof}
Choose \(c\) outside the following finite sets of values modulo one.
Exclude the heights of vertices, the values of constant edge restrictions,
and values at isolated coincidences of the height functions from two
sectors along an edge. Also exclude levels where parallel level lines
on a page coincide without the two height functions agreeing identically
modulo one. To see finiteness, work on bounded lifted representatives.
All height functions are affine, with only finitely many relevant integer
translates. If the gradients on a page are proportional with ratio
different from one, each translate pair yields at most one coincident
level. For identical gradients coincidence requires identical heights
modulo one.

At least one chord is not paired with a coincident chord. Otherwise,
subdividing the trace at its vertices and transverse crossings would
give the zero chain modulo two. The retraction to \(P_F\) takes the
meridian to a nonzero class in \(H_1(M;\mathbb F_2)\), as its intersection
with a Seifert surface is odd. Cut the parameter circle at an interior
point of an unpaired chord away from crossings. Give its successive
edge hits parameters \(0<t_p<1\). For \(\eta>0\) small move each hit
along its power-diagram edge to the point \(p_\eta\) determined by
\begin{equation}\label{eq:split}
 h(p_\eta)=h(p)+\eta t_p
\end{equation}
in the same lift. Join consecutive displaced endpoints by chords.
The edge derivatives are nonzero. On each side the cyclic orders and
disjointness persist, and adjacent polygons use the same endpoint.
Varying \(\eta\) thus gives an isotopy on the torus.

If several sectors hit the same position \(s_0\) on a spine edge, the
corresponding restrictions in a common affine parameter agree modulo
one, with the same nonzero derivative \(d\). The new positions are
\(s_0+\eta t_p/d\). The normal feet of different sectors are distinct
on the quotient torus. Indeed, a deck transformation matching two such
feet in a common lift would match their equal-length normal segments
and fix the common cut point, contrary to freeness. Thus the parameters
are distinct.

For two coincident chords choose one common affine height equal to \(c_0\)
on the old chord. The two traversals occupy intervals \(I_1,I_2\)
with disjoint interiors, neither containing the cut. Their displaced
chords lie in \(c_0+\eta I_1\) and \(c_0+\eta I_2\). If the bands touch,
each attains the shared height at just one endpoint. These are different
old endpoints, by distinctness of the two normal feet at the same end.
The displaced endpoints stay apart. Originally parallel disjoint chords
remain disjoint. A transverse crossing after displacement can therefore
only involve originally nonparallel lines, with their determinant sign
unchanged. This includes crossings moving into the page from its boundary.
There are just two sides, with disjoint chords on each. The last assertion
follows by using the original straight fiber at the edge in question.
\end{proof}

\subsection{Reference angles}
On every piece of a cut page traverse the boundary counterclockwise.
Keep the direction on old sides and assign to each oriented chord
segment the direction of its original chord, with the matching sense.
At a genuine corner take the exterior turn of these reference vectors.
A collinear mark on a straight old side contributes zero. At all genuine
corners the turn lies strictly between zero and \(\pi\). For old corners
this follows from convexity, for the other two kinds from
Lemma~\ref{lem:separate}. Rotating the actual directions back to the
reference directions preserves every determinant sign at a genuine
corner if \(\eta\) is sufficiently small. The winding number stays one.
Consequently the sum around \emph{each} piece is exactly \(2\pi\), even
for a narrow piece bounded by formerly coincident chords.

At an old corner the normals to the two power-diagram sides are positive
multiples of \(u-v\) and \(w-v\) for consecutive neighbors \(u,w\).
The turn is the angle at \(v\) of the horospherical section of the
dual canonical cell, hence its dihedral angle. At an edge passage, the
two incident pages see one reference line from the common sector.
The four turns come in equal opposite pairs \(u,\pi-u\).
The same assertion at a double point follows by intersecting two
reference lines. All corners in the meridian disk are assigned zero.

% Reference directions are fixed before dual subdivision.

\subsection{Subdivision and the meridian disk}
\begin{proof}[Proof of Proposition~\ref{pr:ford}]
A spine edge dual to a canonical polygon \(F\) has a transverse disk
with a radial graph. Replace this graph in the middle of the edge by
the planar trivalent tree dual to the chosen triangulation of \(F\),
times the edge interval. Leaves attach to the old pages. In small balls
about old spine vertices insert the duals of the triangulated canonical
three-cells. Their boundary graphs agree with those of the trees.
Choose the balls disjoint from the trace.

An edge passage from a corner \(Q\) of \(F\) is now routed, at its own
interval level, along the sector between the two leaves adjacent to \(Q\).
The unique tree path visits the triangles of the \(Q\)-fan in order.
On the torus this replaces an arc inside a small disk by an isotopic
arc with the same endpoints. Distinct passages use disjoint levels.
In particular we still have the original meridian, with its slope
unchanged.

\IfFileExists{ford.pdf}{
\begin{figure}[htbp]
 \centering
 \includegraphics[width=.98\linewidth]{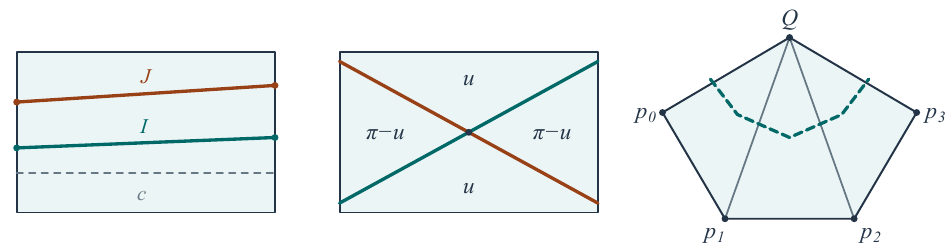}
 \caption{Local data for a meridian. Left, two chords separated by
 endpoint shifts on disjoint traversal intervals \(I,J\) from a common
 level \(c\). Center, the exterior turns at a page crossing. Right, a
 passage at \(Q\) through three triangles
 of a subdivided polygon. The dashed path records the order of the
 triangles met by the trace.}
 \label{fig:ford}
\end{figure}
}{}

Fill \(M\) with a solid torus along that meridian. Extend its meridian
disk through the collar to the trace on the subdivided spine. Call the
resulting disk with attaching map \(D\). Its interior is embedded. The
attaching map on the spine may have double points. The complement of
the enlarged spine is an open ball, since the collared solid torus cut
along the primitive disk is a ball. This can be seen by first cutting
outside a small regular neighborhood of the spine. The dual edge
through \(D\) can be taken to be the standard core arc in this cut
ball, so after regluing it represents \(K\).

Here are the local links. An ordinary point of a trace segment has
three incident sheets. At a passage through a trivalent spine edge,
a new arc joins two of the three edges of the theta link, subdividing
each once, and the resulting graph is the tetrahedral graph. At a
page crossing the four endpoints alternate on an equator, and the
two joining arcs lie in opposite hemispheres. This is again the
tetrahedral graph. Old vertices retain their links. The open regions
are disks, namely the cut pages, the regions of the new diagonal pages
and the interior of \(D\). Dualizing these local models gives a
one-vertex triangulation with spherical vertex link. At a passage we
get one occurrence of the knot edge. At a crossing there are two
opposite occurrences.

For the angles in a fan, list its triangles as
\(Qp_{j-1}p_j\), \(1\le j\le s\). Replace \(Q\) by two copies \(A,B\).
In \(ABp_{j-1}p_j\) give \(AB,p_{j-1}p_j\) angle zero, give
\(Ap_{j-1},Bp_j\) angle \(u\), and give the other pair \(\pi-u\).
Here \(u\) is the reference turn on the first side, and the choice
of side is propagated along the fan. To check its consistency put \(Q\)
at infinity. The polygon is vertical and the remaining vertices lie
in order on a line in the boundary plane. Thus the reference line
crosses each successive triangle with the same sense, and the endpoint
turns agree with the two old pages. At a double point give both disk
corners angle zero and use the two pairs of opposite reference turns.

For an old canonical edge, subdivision splits each old dihedral angle
exactly into the incident geometric angles. The endpoint and crossing
turns on each cut page are unchanged, and occurrences as a fan base
contribute zero. The reference-angle computation therefore balances
each resulting edge. On a diagonal internal to a polygon, a cut
receives \(u+(\pi-u)=\pi\) on each side from two consecutive fan
triangles. At each end the tetrahedra inside one three-cell give a
half-disk of angle \(\pi\). Thus each interval between cuts, or between
a cut and an end, receives \(2\pi\), also when there are no cuts.
A diagonal internal to a three-cell is untouched and already balanced.
This proves the weight equations. Increasing each zero type a little
and subtracting half the increase from each remaining type gives positive
approximations.

Deleting the disk and rejoining the page pieces recovers the marked
\(X\). Each old triangle has a chain of passages along its dual interval
ending at its two face slots, even when these belong to the same
tetrahedron. In a canonical edge page, make one vertex per piece,
one dual edge across each interior chord segment and a square around
each crossing. This complex is the interior dual of a subdivided disk.
Removing a boundary collar in the barycentric subdivision retracts the
disk onto it. In particular it is connected and contractible. The
corresponding object for a polygonal diagonal is a path, and for an
internal diagonal it is a point.

Orient the knot edge consistently and pull the old edge directions
back from \(X\). A single occurrence replaces a vertex in an ordered
triangle by consecutive vertices \(A<B\). A double occurrence replaces
the two ends of an ordered edge by two such consecutive pairs.
The induced orders agree on every paired face. This proves all assertions.
\end{proof}
% End of the geometric construction.

\section{The face integral and its quadratic form}\label{sec:faces}

\subsection{Conventions}
Choose \(0<\bu\le1\) for \(0<\hbar\le1/4\) and
\(\bu=e^{\ii\vartheta}\), \(0<\vartheta<\pi/2\), for \(\hbar>1/4\).
Set \(C=1/(2\sqrt\hbar)\), \(\cb=\ii C\). We use
\cite[Appendix~B]{AKnew} with
\begin{equation}\label{eq:dilog}
 \Ph(z)=\exp\left(\int_{\R+\ii0}
 \frac{e^{-2\ii zw}}{4\sinh(\bu w)\sinh(w/\bu)w}\,\dd w\right),
 \qquad |\Imag z|< C .
\end{equation}
The contour runs above zero. We use the reflection, unitarity and
difference identities in these conventions,
\begin{align}
 \Ph(z)\Ph(-z)&=\exp\!\left(\ii\pi z^2+
                     \ii\pi(\bu^2+\bu^{-2})/12\right), \label{eq:reflect}\\
 \overline{\Ph(z)}&=1/\Ph(\bar z),\qquad
 \Ph(z-\ii\bu/2)=(1+e^{2\pi\bu z})\Ph(z+\ii\bu/2). \label{eq:unit}
\end{align}

In an ordered tetrahedron let \(a,b,c\) be the angles at \(01,02,03\)
divided by \(2\pi\), so \(a+b+c=1/2\). For two charges define
\begin{align}
 \mathfrak p(u,v)&=-\pi u(u+v)+\pi[4(u-v)+1]/24,\label{eq:p}\\
 \psi_{u,v}(y)&=\frac{\exp(2\pi u y/\sqrt\hbar+\ii\mathfrak p(u,v)/\hbar)}
                     {\Ph(y-2\cb(u+v))}.\label{eq:psi}
\end{align}
Let \(\widehat f(s)=\int e^{-2\pi\ii sy}f(y)\,\dd y\). The charged
Fourier identities of \cite[Section~4]{AK} and
\cite[(17)--(22)]{AKnew} are
\begin{equation}\label{eq:fourier}
 F_{a,c}(s):=e^{-\ii\pi s^2}\widehat\psi_{a,c}(s)
 =e^{-\ii\pi/12}\psi_{c,b}(s),\qquad
 \widehat\psi_{a,c}(-s)=e^{\ii\pi/12}\overline{\psi_{b,c}(s)} .
\end{equation}
For strictly positive charges these are Schwartz functions. For example,
on closed substrips in \eqref{eq:dilog} one can use a fixed small
positive imaginary displacement of \(w\). At the negative real end this
gives exponential convergence of \(\Ph\) to one, also after
differentiation. Reflection gives the other end. The linear charge
factors then give strict exponential decay in both directions.

Index the real face variables \(x_i\) by the opposite vertices and put
\(v=x_3-x_2\). The positive tetrahedral kernel is
\[
 \delta(x_0-x_1+x_2)\,e^{2\pi\ii x_0v} F_{a,c}(v).
\]
The negative kernel is its complex conjugate. Identify paired face
variables and integrate once per face with Lebesgue measure
\cite[Section~4]{AK}, \cite[(98)--(101)]{AKnew}. Both the exterior
and the punctured filled manifold have \(H_2=0\), the homological
admissibility condition used here. We always evaluate at positive
shapes before taking a limit.

Let \(\eps=\pm1\) be the orientation sign of the ordered tetrahedron
and \(\Delta=(1+\eps)/2\). Insert \(q=-\eps v\) by a delta with unit
Jacobian. By \eqref{eq:fourier}, the factor left in the state after
putting the quadratic exponential into the kernel is
\[
 h_{\al,T}(q)=e^{\ii\pi/12}\overline{\psi_{u,v_1}(q)},\qquad
 (u,v_1)=
 \begin{cases}
 (b,c)&\eps=1,\\
 (c,b)&\eps=-1 .
 \end{cases}
\]
Write \(h_\al\) for the tensor product of these factors. With multipliers
\(y_1,y_2\) for the two deltas, the phase in units of \(2\pi\ii\) is
\begin{equation}\label{eq:local}
 S_T=y_1(x_0-x_1+x_2)+y_2(x_2-x_3-\eps q)-q x_0-\Delta q^2/2 .
\end{equation}
For \(n\) tetrahedra the \(2n\) face variables and \(2n\) multipliers
form a column \(w\). Write
\begin{align}
 S(w,q)&=\sum_T S_T
   =\tfrac12 w\ttop H w+w\ttop Nq+\tfrac12 q\ttop Rq ,
                                                        \label{eq:total}\\
 L_X(f)&=\int e^{2\pi\ii S(w,q)}f(q)\,\dd w\,\dd q ,
 \qquad Z_\hbar(X,\al)=L_X(h_\al).                     \label{eq:L}
\end{align}
All three matrices are integral, and \(H,R\) are symmetric. The same
notation with subscript \(Y\) applies to the closed triangulation.

\subsection{An integration rule}
We record the interpretation of quadratic integrals to be used below.
Suppose \(D\) is real symmetric and \(L\) linear with
\(\ker D\cap\ker L=0\). Then
\(\int e^{\ii\pi u\ttop D u}f(Lu)\,\dd u\) for \(f\in\Sch\) is the
cutoff-independent limit obtained with \(\chi(\delta u)\),
\(\chi\in\Sch,\ \chi(0)=1,\ \delta\downarrow0\). Indeed,
\(\|u\|\le c(\|Du\|+\|Lu\|)\). Off the unit ball use a smooth conical
partition. In the region where \(\|Lu\|\) dominates a positive multiple
of \(\|u\|\), use Schwartz decay. In the remaining region integrate by
parts with
\[
 \frac{Du\cdot\nabla_u}{2\pi\ii\|Du\|^2}.
\]
The coefficients and their derivatives have the required negative
degrees, and the cutoff derivatives are uniformly bounded. Sufficiently
many integrations give an integrable bound by finitely many Schwartz
seminorms. Linear sources in a compact set obey the same estimate.

In particular real changes of variables are allowed. To integrate an
invertible internal block, complete the square and use a product cutoff
in the separated variables. With the phase \(\ii\pi u\ttop D u\) the
factor is \(e^{\ii\pi\sign(D)/4}/\sqrt{|\det D|}\), where \(\sign\)
counts positive eigenvalues minus negative ones. A multiplier and a
unit pivot give a block \(\left(\begin{smallmatrix}0&1\\1&d\end{smallmatrix}\right)\)
of determinant \(-1\) and signature zero. Null directions of the internal
block yield deltas in independent linear coordinates of the test
variables when the full rank condition holds. This follows by using the
coordinates as Fourier variables. Inserting a partial Fourier transform
of a state is justified first with a cutoff in the new variables, then
by convergence in \(\Sch\). The rank checks below also apply after
these operations. In particular no free volume of a null direction is
assigned a numerical value.
% End of the face convention.

\section{The integral lattice of the face relation}\label{sec:lattice}

Define the stationary relation by
\begin{equation}\label{eq:stat}
 Hw+Nq=0,\qquad p=-N\ttop w-Rq .
\end{equation}
We use \(\T=\R/\Z\) as well as \(\R\). Over \(\T\) we use only
the integral linear equations, never a half-integral phase.
Write \(x_i^\vee\) for the signed dual face variable, so that locally
\begin{equation}\label{eq:xdual}
 p=x_0+\eps y_2+\Delta q,\qquad
 (x_0^\vee,x_1^\vee,x_2^\vee,x_3^\vee)
      =\eps(y_1-q,y_1,y_1+y_2,y_2).
\end{equation}
The derivative in a face slot is \(\eps(-1)^i x_i^\vee\). The two
incidence signs at a glued face are opposite. Thus \(x,x^\vee\)
match separately across a face.

\begin{lem}[Saturation]\label{lem:sat}
For \(X\) and \(Y\), the integer matrix \([H\ N]\) is onto the full
integer lattice in its target. In either coefficient group \(w\) is
unique given a solution \((q,p)\). Over \(\R\) the projected relation
is Lagrangian.
\end{lem}
\begin{proof}
Put \(q=p=0\). Then \(x_2=x_3\), \(x_1=x_0+x_2\) and
\(x_0=-\eps y_2\). On an ordered triangle \(ijk\) place
\(x,x-x^\vee,-x^\vee\) on \(ij,ik,jk\), respectively. The values
agree within a tetrahedron, since in the order \(01,02,03,12,13,23\)
they are
\[
 (x_2,x_1,x_1-x_1^\vee,x_0,x_0-x_0^\vee,-x_0^\vee).
\]
They form a closed one-cochain. The one-point compactification of the
interior of \(M\) collapses \(T\), killing the meridional generator of
\(H_1(M;\Z)\). The closed space for \(Y\) is \(S^3\). Thus in either
case the cochain is exact, hence zero because there is one vertex.
All face variables and multipliers vanish.

This proves injectivity of \([H\ N]\ttop\) over both \(\R\) and
\(\T\). Smith normal form gives full row rank and all invariant factors
one. The solution space of the first equation of \eqref{eq:stat} is
therefore of dimension \(n\), and over \(\T\) it is connected.
The real relation is isotropic by symmetry of the Hessian in
\eqref{eq:total}. Injectivity of its projection gives the assertion.
The same rank statement verifies the cutoff condition of
Section~\ref{sec:faces} with \(q\) as test variable.
\end{proof}

\subsection{Edge potentials}
On lifted edges of \(X\) take potentials satisfying
\(u_{\gamma e}=u_e+\chi(\gamma)\) for an additive character \(\chi\)
of \(G\). Each lifted edge has trivial stabilizer. There are \(n\)
quotient edges by Euler characteristic. On an ordered face \(ijk\) put
\[
 x_{ijk}=u_{jk}-u_{ik},\qquad x^\vee_{ijk}=u_{ij}-u_{ik}.
\]
Substitution of \(y_1=\eps x_1^\vee,\ y_2=\eps x_3^\vee\)
in \eqref{eq:stat} gives
\begin{equation}\label{eq:potential}
 q=\eps(u_{02}+u_{13}-u_{03}-u_{12}),\qquad
 p=u_{01}+u_{23}-u_{13}-u_{02}+\Delta q .
\end{equation}
The face values descend, and these formulas solve the equations on
all slots. For \(Y\) use potentials on the \(n_Y+1\) quotient edges,
where \(n_Y\) is its number of tetrahedra.

\begin{lem}\label{lem:parameters}
Fix the potential on one representative edge to be zero. For \(X\) the
remaining \(n-1\) representative potentials and \(\chi(m)\)
parametrize \eqref{eq:stat} isomorphically over both \(\R\) and \(\T\).
For \(Y\) the analogous parameters are the \(n_Y\) remaining potentials.
\end{lem}
\begin{proof}
For \(X\), \(H_1(M;\Z)\) is infinite cyclic generated by \(m\), so
\(\chi(m)\) is free. If the projected point is zero, the preceding
lemma gives \(x=x^\vee=0\). All three edge potentials on each
triangle coincide. Connectivity makes all lifted potentials equal,
forcing \(\chi=0\). This argument works without division by two,
including on the circle. The parameter homomorphism is injective
between spaces of the same dimension, hence onto over the reals and
onto the connected solution torus. The identical kernel argument
applies to the quotient potentials for \(Y\).
\end{proof}

The induced measure on \(Hw+Nq=0\) from
\(\delta(Hw+Nq)\,\dd w\,\dd q\) gives volume one to a fundamental
domain of its integral kernel. Indeed, unimodular operations reduce
the constraint matrix to \([I\ 0]\). Lemma~\ref{lem:parameters}
identifies this lattice with the standard parameter lattice since the
same real change induces a torus isomorphism. Thus the measure is
\(\dd^{n-1}u\,\dd\chi(m)\) in the exterior. This argument fixes the
unit of the surviving coordinate. We will compute the full complex
normalization separately.

\subsection{Peripheral rows and their units}
Use logarithmic shape coordinates in cyclic order \(Z,Z',Z''\),
assigned to \(01,03,02\) if \(\eps=1\) and \(01,02,03\) if
\(\eps=-1\). Their homogeneous increments are \((q,p-q,-p)\).
We use \(z'=1/(1-z)\), \(z''=1-1/z\) for the corresponding shapes,
with positive imaginary parts at the complete point. Equivalently one
can reflect the entire development when changing the convention for
the oriented cross ratio. This simultaneous choice preserves all
unsigned angles.

Take the usual sum of corner angles around an edge, or the signed sum
along a normal peripheral curve, counting each corner once. For a curve
use opposite signs for corners on the two sides of the oriented arc.
After eliminating \(Z'\), denote any such row by \(r=(a_r,b_r)\)
and set
\begin{equation}\label{eq:rows}
 h_r(q,p)=a_rq-b_rp,\qquad w_r=(b_r\ttop,a_r\ttop).
\end{equation}
Thus \(a_r,b_r\) are the coefficients of \(Z,Z''\) after elimination.
In particular there is no halving of a peripheral row. Formula
\eqref{eq:potential} sends a unit quotient edge potential to \(w_e\).
The edge rows are mutually isotropic and pair trivially with peripheral
rows. The two peripheral rows pair by twice oriented intersection
\cite[Theorem~4.1 and Section~5]{Neu}. Orient the peripheral basis so
\begin{equation}\label{eq:twice}
                   h_\ell(w_m)=2 .
\end{equation}

For completeness, the period of a character can be read off without a
choice of peripheral basis in the symplectic space. On a triangle \(f=jab\)
put \(\Psi_f(j)=u_{ja}+u_{jb}-u_{ab}\). An arc at \(j\) from the face
opposite \(k\) to the face opposite \(l\), cutting off the edge \(jd\),
has signed increment
\[
 \Psi_{f_l}(j)-\Psi_{f_k}(j)
       =(u_{jk}-u_{dk})-(u_{jl}-u_{dl})
\]
up to one overall orientation sign, by \eqref{eq:potential}. Adding
a common constant to the three potentials adds that constant once to
\(\Psi\). Telescoping on a lifted curve gives
\begin{equation}\label{eq:once}
 h_m=\pm\chi(m),\qquad h_\ell=0
\end{equation}
on the exterior relation. This also holds modulo one. In particular
the slice \(h_m=0\) consists exactly of the quotient edge potentials.
The real exterior relation, denoted \(\Lambda_\ell\), is given by all
edge equations and \(h_\ell=0\), by dimension and \eqref{eq:twice}.
Equations \eqref{eq:twice} and \eqref{eq:once} concern different maps.
Confusing them would change the meridional measure.
% End of lattice normalization.

\section{The meridional Fourier variable and the Fresnel phase}\label{sec:exterior}

For column vectors \(Q,P_0\) put
\[
 W(Q,P_0)f(y)=e^{2\pi\ii P_0\ttop(y-Q/2)}f(y-Q).
\]
If \(z\in\Lambda_\ell\), then \(L_X(W(z)f)=L_X(f)\). Indeed, translate
\((w,q)\) by the stationary lift of \(z\) in \eqref{eq:L}. The modulation
cancels the linear term, and homogeneity cancels the constant. The
same proof applies to \(Y\) with its own stationary relation.

For a test state define the following transform, initially as a
tempered distribution in \(x\),
\begin{equation}\label{eq:Mdef}
 \mathcal M_X(f;x)=\int_{\R} e^{2\pi\ii tx}
                    L_X(W(tw_m)f)\,\dd t .
\end{equation}
The exterior function and its angle-dependent version are
\begin{equation}\label{eq:Jdef}
 \J_X(\hbar,x)=\mathcal M_X(h_{\ac};x),\qquad
 \J_{X,\al}(\hbar,x)=\mathcal M_X(h_{\al};x).
\end{equation}
There is no filling input in these definitions. Changing the sign of
\(m\) reflects \(x\). Adding edge rows to a peripheral representative
has no effect, by the invariance above and symplectic orthogonality.

\subsection{Coordinates}
Take all edge rows except one and append the actual meridional row
last. Write the pair of resulting \(n\)-by-\(n\) matrices as \((A,B)\).
They have joint row rank \(n\) by Lemma~\ref{lem:parameters} and
\eqref{eq:twice}, and \(AB\ttop=BA\ttop\). One may cyclically change a
set \(J\) of columns, each at most once, so that \(B\) becomes invertible.
Indeed \((A+\ii B)(A+\ii B)^*=AA\ttop+BB\ttop>0\), so a term in the
column expansion of \(\det(A+\ii B)\) is nonzero. The cycle
\((Z,Z',Z'')\mapsto(Z'',Z,Z')\) sends a column pair to \((B_j-A_j,-A_j)\).
In phase space it acts by
\[
 (q,p)\longmapsto(-p,q-p),\qquad
 Tf(z)=e^{\ii\pi z^2}\int e^{2\pi\ii zy}f(y)\,\dd y .
\]
Substitution verifies \(TW(q,p)T^{-1}=W(-p,q-p)\).
Write \(T_J\) for the product of these partial operators. From
\eqref{eq:fourier},
\begin{equation}\label{eq:T}
 T\overline{\psi_{u,v}}
    =e^{\ii\pi/12}\overline{\psi_{v,1/2-u-v}}.
\end{equation}
From now on an upper index \(o\) marks original coordinates. Unmarked
rows are in the chart with invertible \(B\). Put
\begin{equation}\label{eq:Gv}
 \Ga=B^{-1}A,\qquad v_0=B^{-1}e_n,\qquad s=b_\ell v_0 .
\end{equation}
Then \(\Ga=\Ga\ttop\) and \(a_\ell-b_\ell\Ga=2v_0\ttop\), by
pairing with the rows of \((A,B)\).

\subsection{One real Hessian}
Let \(y_j=z_j\) for \(j\notin J\) and take internal variables
\(\xi=(w,t,y_J)\). For fixed \(z,x\) define
\begin{align}
 P_x(\xi,z)
 &= S\bigl(w,y+t(b_m^o)\ttop\bigr)
    +t a_m^o\bigl(y+t(b_m^o)\ttop/2\bigr) \notag\\
 &\hspace{18mm} -\sum_{j\in J}(z_jy_j+z_j^2/2)+t x ,
 \qquad D_X=\partial_\xi^2P_x .                         \label{eq:D}
\end{align}
This is exactly the phase of \eqref{eq:Mdef} after translating the input
of \(W\) and inserting \(T_J^{-1}\) on the state \(T_J f\).
In particular \(D_X\) is symmetric integral and independent of \(z,x\).

\begin{prop}[Finite kernel and signed normalization]\label{pr:D}
There is an isomorphism of finite groups
\[
 \ker(D_X:\T^{\dim\xi}\to\T^{\dim\xi})
       \ \cong\ \ker(B\ttop:\T^n\to\T^n).
\]
Consequently \(D_X\) is nonsingular, \(|\det D_X|=\ddet\), and
with \(\kappa_X=\exp(\ii\pi\sign(D_X)/4)\) one has
\begin{equation}\label{eq:mainGaussian}
 \mathcal M_X(f;x)=
 \frac{\kappa_X e^{\ii\pi s x^2/2}}{\sqrt{\ddet}}
 \int_{\R^n} e^{-\ii\pi z\ttop\Ga z-2\pi\ii x v_0\ttop z}
                 (T_J f)(z)\,\dd z .
\end{equation}
The signature and \(B\) in this formula use the same chart.
\end{prop}

\begin{proof}
Write \(q^o=y+t(b_m^o)\ttop\) and \(p^o=-\partial_q S(w,q^o)\).
Stationarity in \(w\) gives the original relation.
Subtract \(tw_m^o\) from \((q^o,p^o)\) to obtain
\((\tilde q,\tilde p)\). Stationarity in \(t\) gives
\(h_m(q^o,p^o)+x=0\), and in \(y_J\) gives \(-\tilde p_J=z_J\).
Thus the positions after cycling the subtracted point are \(z\).

Set \(z=x=0\) and take these \emph{linear} equations modulo one.
By Lemma~\ref{lem:parameters} and \eqref{eq:once} the old point has
the unique expression \(\sum_{e\ne e_0}u_e w_e^o\), with \(e_0\) the
deleted edge. The zero position requirement after subtracting and
cycling is precisely
\[
                B\ttop (u,-t)\ttop=0\pmod1
\]
where \((u,-t)\) lists the \(n\) scalar parameters as a row.
Conversely each such tuple recovers the old point and its unique
internal lift \(w\), then \(t\) and \(y_J\). This proves the kernel
isomorphism. The group on the right has order \(\ddet\). A singular
integer matrix has an infinite torus kernel. For a nonsingular one its
kernel order is its absolute determinant, proving both claims.

Work now over the reals with arbitrary \(z,x\). Write \(p\) for the
momentum after subtraction and cycling. Then
\[
 Az-Bp=-e_n x,\qquad p=\Ga z+v_0x,\qquad
 0=h_\ell(z,p)+2t=2v_0\ttop z-sx+2t.
\]
The last equality uses the old longitude equation, which held before
subtracting \(tw_m\). The reduced phase has \(z\)-gradient \(-p\)
and \(x\)-derivative \(t\). Its value at zero is zero. It is therefore
\[
            -z\ttop\Ga z/2-xv_0\ttop z+s x^2/4.
\]
No division by \(s\) has occurred. Fresnel integration in \(\xi\)
now gives \eqref{eq:mainGaussian}. The constants from \eqref{eq:T}
are in \(T_J f\) and are counted there exactly once.

For the distributional step, first pair with a Schwartz function in
\(x\). Its inverse Fourier transform gives Schwartz decay in \(t\),
while the seminorms of \(W(tw_m)f\) grow at most polynomially.
This justifies the initial transform. In \eqref{eq:D} the internal
block is nonsingular, so the cutoff rule in Section~\ref{sec:faces}
allows the indicated elimination with \((z,x)\) as test variables.
The right side of \eqref{eq:mainGaussian} is Schwartz in \(x\), since
\(v_0\ne0\) and one restricts a Schwartz Fourier transform to a line,
then multiplies by a quadratic phase. Fourier inversion shows that the
original coefficient of \(t\) is also Schwartz, and the two transforms
agree pointwise.
\end{proof}

Taking \(t=0\) in the inverse transform proves \eqref{eq:exterior}.
Smooth dependence on \(\hbar\) follows locally from \eqref{eq:dilog},
the charge bounds and reflection. Near \(\bu=1\), dependence on
\(\log\bu\) in the unitarity-rewritten states is analytic and even by
\(\bu\leftrightarrow\bu^{-1}\). Since \(1/(4\hbar)=\cosh^2(\log\bu)\),
this gives smoothness through \(\hbar=1/4\).
% End of the exterior computation.

\section{The filling kernel and the actual slope}\label{sec:fill}

We now keep \(X\), its marking and its order fixed. Use the order on
\(Y\) obtained in Proposition~\ref{pr:ford}. There are \(k\) added
tetrahedra. Denote by \(m_j\in\{1,2\}\) the number of occurrences of
the knot edge in the \(j\)-th one, and write \(\mathbf m=(m_j)_{j=1}^k\).
Thus \(\mathbf m\) counts occurrences and \(m\) denotes a slope.

\subsection{Local elimination before taking a residue}
Let the knot edge be \(AB\), \(A<B\). Its possible positions are
\(23,01,12\), and the opposite pair \(01,23\). Cyclically permute the
\emph{charges} to put the knot type first. Thus
\((a'_j,b'_j,c'_j)=(a,b,c)\) in the first, second and double cases,
and \((c,a,b)\) for \(12\). Separate one function per tetrahedron,
\begin{equation}\label{eq:polar}
 f_j^+(r)=F_{a'_j,c'_j}(r),\qquad
 f_j^-(r)=\overline{F_{a'_j,c'_j}(-r)} .
\end{equation}
In an original \(a\)-type the insertion is \(\delta(r-\eps v)\).
In a \(c\)-type it is
\begin{equation}\label{eq:cinsert}
      e^{-\ii\pi\eps/12}\exp(\ii\pi\eps r^2+2\pi\ii vr).
\end{equation}
Indeed, \eqref{eq:fourier} gives
\(F_{a,c}(v)=e^{-\ii\pi/12}\psi_{c,b}(v)\). Invert the transform
of \(\psi_{c,b}\) and conjugate with \(r\mapsto-r\) for negative
orientation. This explains the common sign of \(vr\).

Call a face \(ABp\) incident to the knot a ridge face. If \(p<A\),
use the Fourier kernel \(e^{2\pi\ii\eps(-1)^i x_i h_i}\) on this
face in slot \(i\). If \(p>B\), put \(h_i=x_i\).
The transforms on the two sides of a paired face have opposite signs,
so their bilinear contraction preserves the measure. The other two
faces in a single occurrence are called end faces.

After setting \(x_1=x_0+x_2\), the complete local calculation is
as follows. Each equality in the middle columns stands for a delta
of its difference. The last column is in units of \(2\pi\ii\).
\begin{center}
\small
\setlength{\tabcolsep}{4.7pt}
\renewcommand{\arraystretch}{1.29}
\begin{tabular}{@{}cccc@{}}
\toprule
Knot slots & Ridge constraint & End constraint & Remaining phase\\
\midrule
\(23\) & \(h_1-h_0=\eps r\) & \(x_3-x_2=\eps r\) & \(-\eps x_2h_1\)\\
\(01\) & \(h_3-h_2=\eps r\) & \(x_1-x_0=h_2\) & \(x_0r\)\\
\(12\) & \(h_3-h_0=\eps r\) & \(x_1-x_2=h_0\) &
\(-\eps/24+\eps r^2/2-x_2(\eps h_0+r)\)\\
\(01,23\) & \(\begin{gathered}h_1-h_0=\eps r\\h_3-h_2=\eps r\end{gathered}\)
 & none & \(-\eps h_1 h_2\)\\
\bottomrule
\end{tabular}
\end{center}
For \(23\) the \(x_0\) coefficient is \(\eps(v+h_0-h_1)\).
For \(01\) both ridges are untransformed and \(\eps v=r\).
For \(12\) the \(x_3\) coefficient is \(\eps h_0+r-\eps h_3\).
In the last row set \(x_2=h_2,\ x_3=h_3\) in the first calculation
and retain both deltas. Every eliminated pivot has absolute value one.

Traverse the link of the directed knot edge with
\((A,B,p_{\rm in},p_{\rm out})\) positively oriented. In each of the
four rows one gets \(h_{\rm out}-h_{\rm in}=-r\) per occurrence.
For example at \(12\) the positive order is \((1,2,0,3)\) if
\(\eps=1\), so the passage goes from \(h_3\) to \(h_0\).
Only \(12\) switches between low and high third vertices. The numbers
of switches in the two directions agree, hence
\(\sum_{K=12}\eps=0\). All constant phases in the table cancel.

Keep one original ridge coordinate \(t\). Successive differences on
the link give exactly
\begin{equation}\label{eq:ridge}
            \dd t\,\delta(\mathbf m\cdot r)\,\dd^k r .
\end{equation}
This is a delta of the displayed linear form, with no normalization
of its coefficient vector. A double occurrence has coefficient two in this linear form and contributes
a single state in \eqref{eq:polar}.

Each end constraint is a translation along a finite chain between
external face slots. Eliminate the intermediate variables in order
along the chain, retaining one variable of the old face. Each additional
phase is quadratic. The surviving tetrahedra still have their own
original state arguments \(q\), enforced by the multipliers in
\eqref{eq:local}. Thus the original face integral takes the form
\begin{equation}\label{eq:Yint}
 Z_\hbar(Y,\al)=\int\delta(\mathbf m\cdot r)
       \prod_{j=1}^k f_j^{\eps_j}(r_j)\,
       \mathcal K_r(h_{\al|X})\,\dd^k r ,
\end{equation}
where \(h_{\al|X}\) uses the charges on the surviving tetrahedra,
whether balanced there or not. On \(\mathbf m\cdot r=0\),
\[
 \mathcal K_r(f)=\int e^{2\pi\ii P(w,q;t,r)}f(q)
                \,\dd w\,\dd q\,\dd t .
\]
Here \(P\) is a homogeneous real quadratic polynomial. Its restriction
at \(t=r=0\) is exactly \(S(w,q)\), since the end pairings become the
identity and the constant phases have canceled. We justify the joint
integrations below before specializing \(r\). In particular no value
of the delta in \eqref{eq:ridge} at its singular point is used.
% End of the ridge table.

\subsection{A unit lift and its periods}

\begin{lem}\label{lem:unit}
There are \(w_*,q_*,p_*\) with
\[
 P_w(w_*,q_*;1,0)=P_t(w_*,q_*;1,0)=0,\qquad
 p_*=-P_q(w_*,q_*;1,0).
\]
They satisfy the exterior edge equations and
\begin{equation}\label{eq:slope}
 h_m(q_*,p_*)=0,\qquad h_\ell(q_*,p_*)=2\sigma,\qquad
 \sigma\in\{1,-1\}.
\end{equation}
\end{lem}
\begin{proof}
On the pieces of each old page start at height zero and add one on
crossing a trace from the \(A\) to the \(B\) side of the cooriented
disk. Subtract one for the reverse crossing. The height is single
valued. Indeed each chord is cooriented, and the increments around a
square of the interior dual sum to zero. That dual is contractible by
Proposition~\ref{pr:ford}. For a diagonal page use its path or its
single piece. Use these heights as quotient edge potentials of \(Y\)
and give the knot edge any potential. Then
\[
                   u_{Bp}-u_{Ap}=1
\]
on every ridge triangle \(ABp\). This holds for each occurrence at a
crossing because the two height changes commute.

We check that this potential solution descends to the stated derivatives
of \(P\). At stationarity \(h_i=x_i\) for a high third vertex, and
\(h_i=-x_i^\vee\) for a low one by the Fourier kernel. Both give
\(u_{Bp}-u_{Ap}\). The selected homogeneous angle on every added
tetrahedron vanishes. For a single occurrence this follows by equating
the two differences \(u_{Bp}-u_{Ap}\) at its other vertices in
\eqref{eq:potential}. For a double occurrence either pair gives this
same equality. In an \(a\)-type \(r=-q\). In a \(c\)-type, keeping \(q\)
temporarily, the replacement for \(-\Delta q^2/2\) in \eqref{eq:local}
is \(\eps r^2/2-\eps qr\). Its stationarity equation in \(q\) is
\(p=\Delta q-\eps r\), so \(r\) is again the negative selected angle.
In the \(a\)-type the multiplier for \(r=-q\) absorbs the corresponding
\(q\)-derivative.

Consequently the closed potential gives \(r=0,\ t=1\) and projects
through the eliminations to \(w_*,q_*\). In eliminating a multiplier
and a pivot the pivot equation recovers the multiplier, so derivatives
in the retained variables are unchanged at this solution. A multiplier
for the final \(\mathbf m\cdot r\) affects only derivatives in \(r\),
which are not imposed. The surviving momenta are therefore the
original ones. Adding the edge equations above a given exterior edge
gives its edge equation on \(X\). In a single occurrence the two
angles at the two copies of a long edge cancel and the base angle is
zero. In a double occurrence all four cross edges project to the same
edge and their increments sum to zero.

To compute the periods, follow a curve on the cusp across the paired
face slots, using the endpoint potentials \(\Psi\) of
Section~\ref{sec:lattice}. At an elementary passage replace \(A\) by
\(B\) in an end triangle \(Apq\). Both incident potentials increase by
one, and \(u_{pq}\) does not change. Thus \(\Psi\) jumps by two at the
duplicated vertex and by zero at the other two vertices. In the reverse
direction the jump is minus two.

Here is a topological way to keep the signs and multiplicities in that
count. Represent a peripheral curve by a path in the dual graph of the
truncated cusp triangles, slightly displaced from the ends of the
product regions. Along a face chain the path follows the same corner
through its successive copies. A segment at the duplicated corner
crosses the attaching curve of \(D\) once, and the other two segments
miss it. The crossing signs agree with the chosen coorientation, up
to one overall sign. The page crossings are internal to the edge
regions and can be avoided by the path. Equivalently, in
\(D^2\times\R\) covering the collared filling torus, label consecutive
lifts of the cut-open ball by integers. Exactly the duplicated corner
changes the label by one. The total change is the deck translation
of the curve. Since the fan replacements were isotopies on the torus,
the resulting identity is
\[
 h_\gamma(q_*,p_*)=\pm2\,I_T(\gamma,\partial D)
\]
where \(\partial D\) is read on the torus before attachment and \(I_T\)
is algebraic intersection. The meridian has intersection zero and
the preferred longitude has absolute intersection one. This proves
\eqref{eq:slope} with the actual marking.
\end{proof}

\begin{prop}[Exact filling comparison]\label{pr:fill}
On the hyperplane \(\mathbf m\cdot r=0\) there is a real quadratic
form \(R_1(z,r)\) with \(R_1(z,0)=-z\ttop\Ga z\) such that
\begin{equation}\label{eq:kr}
 \mathcal K_r(f)=\frac{\kappa_X}{\sqrt{\ddet}}
       \int_{\R^n}e^{\ii\pi R_1(z,r)}(T_J f)(z)\,\dd z .
\end{equation}
In particular \(\mathcal K_0(f)=\mathcal M_X(f;0)\) as complex
functionals.
\end{prop}
\begin{proof}
By homogeneity and Lemma~\ref{lem:unit}, polarization gives
\begin{equation}\label{eq:translate}
 P(w+tw_*,q+tq_*;t,0)
  =S(w,q)-t p_*\ttop q-t^2p_*\ttop q_*/2 .
\end{equation}
Indeed Euler's identity at the unit lift gives the last term. This
fixes a possible scalar quadratic phase in \(t\).
For fixed \(t\), translation therefore gives
\(L_X(W(-tq_*,-tp_*)f)\). The edge constraints and \(h_m=0\) put
\((q_*,p_*)\) in the span of the edge vectors and \(w_m\).
By \eqref{eq:twice} and \eqref{eq:slope} its coefficient on \(w_m\)
is exactly \(\sigma\). Edge vectors are in \(\Lambda_\ell\) and are
symplectically orthogonal to \(w_m\). Their Weyl operators can be
removed with no central phase. Integrating in \(t\) and changing
\(t\) to \(-\sigma t\) gives the asserted equality at zero, with
absolute Jacobian one.

For general \(r\), the difference \(P(w,q;t,r)-P(w,q;t,0)\) consists
of a linear source in \((w,q,t)\) with coefficients linear in \(r\),
and a pure quadratic in \(r\). Perform the same translations, including
the edge-vector removal by stationary lifts. After inserting \(T_J^{-1}\)
the internal quadratic block is exactly \(D_X\) of \eqref{eq:D}, up to
the sign change in \(t\). The sources do not change its determinant or
signature. Completing the square proves \eqref{eq:kr}. The only
remaining constraint is the single nonzero row \(\mathbf m\) on the
test variables. These checks justify the joint eliminations leading to
\eqref{eq:Yint} by the integration rule in Section~\ref{sec:faces}.
\end{proof}
% End of the actual slope argument.

\section{Several poles with unrelated rates}\label{sec:poles}

We first take a shape limit \(\al\to\astt\). The weights-only limit
will follow by a separate gauge argument. Continue to use the
cyclically permuted charges of Section~\ref{sec:fill}. Put
\begin{equation}\label{eq:scales}
 A_j=2Ca'_j,\qquad S_0=\mathbf m\cdot A
    =\frac{\omega_Y(K)}{2\pi\sqrt\hbar},\qquad
 B_0=-2\pi\ii,\qquad D_0^{\rm q}=\Ph'(-\cb).
\end{equation}
In particular \(\CalR_\hbar(\omega_Y(K))=\Ph(-\cb+\ii S_0)\).

\begin{lem}[A uniform Fourier estimate]\label{lem:poles}
For \(A_j>0\) let
\[
 U_A(r)=\delta(\mathbf m\cdot r)\prod_{j=1}^k(r_j+\ii A_j)^{-1}.
\]
For \(0<S_0\le S_{\max}\) sufficiently small,
\begin{equation}\label{eq:bound}
 \left|\Ph(-\cb+\ii S_0)\widehat U_A(\eta)
          -D_0^{\rm q} B_0^{k-1}\right|
       \le c_{\hbar,k} S_0(1+\|\eta\|_\infty) .
\end{equation}
The constant is independent of the ratios of the \(A_j\).
\end{lem}
\begin{proof}
The Fourier transform of \((r+\ii A)^{-1}\) is
\(B_0\one_{\eta>0}e^{-2\pi A\eta}\). Inserting the Fourier integral
for the delta translates this product by \(v\mathbf m\), with
\(v\le M(\eta)=\min_j(\eta_j/m_j)\). The half-line integral is absolutely
convergent after pairing with a Schwartz function, as the bound below
also shows. Integration in \(v\) gives
\[
 \widehat U_A(\eta)=\frac{B_0^k}{2\pi S_0}e^{-2\pi E_A(\eta)},\qquad
 E_A(\eta)=\sum_j A_j\bigl(\eta_j-m_j M(\eta)\bigr).
\]
For example, if \(k=1,m_1=2\), this is \(1/(2\ii A_1)\), as required
by the original delta. Since \(m_j\ge1\),
\(0\le E_A\le2S_0\|\eta\|_\infty\). Expand at the simple first zero
\(\Ph(-\cb+\ii S_0)=\ii S_0 D_0^{\rm q}+O_\hbar(S_0^2)\) and use
\(1-e^{-u}\le u\) for \(u\ge0\). This gives \eqref{eq:bound}.
\end{proof}

\subsection{Removal of the individual poles}
In a one-sided neighborhood of the target both \(b'_j,c'_j\) stay
uniformly positive. The functions
\begin{equation}\label{eq:regular}
             g_{j,\al}(r)=(r+\ii A_j)f_j^{\eps_j}(r)
\end{equation}
extend smoothly to the target as a Schwartz family. Indeed for a positive
tetrahedron the denominator in \eqref{eq:psi} is
\(\Ph(r-\cb+\ii A_j)\). Analytic division removes its first zero.
The other zeros stay a positive distance from this line. For a negative
tetrahedron reflection of \(r\) and conjugation leave the same pole at
\(-\ii A_j\). These assertions follow also from the zero set in
\cite[Appendix~B]{AKnew}.

To control the negative real end at the edge of the defining strip, use
\[
 \Ph(z)=(1+e^{2\pi\bu(z+\ii\bu/2)})\Ph(z+\ii\bu).
\]
The shifted argument stays inside the open strip for sufficiently small
\(A_j\), since \(0<\Real\bu<2C\). The prefactor tends to one there.
For the positive real end use \eqref{eq:reflect}. The exponential decay
rates for the two ends are \(2\pi c'_j/\sqrt\hbar\) and
\(2\pi b'_j/\sqrt\hbar\), interchanged for negative orientation.
Slightly decreasing the rates accommodates multiplication by polynomials.
Cauchy estimates on small complex neighborhoods, with Schwarz reflection
for the conjugated factor, give the same bounds for derivatives in the
real and shape variables.

Extend \(R_1\) off \(\mathbf m\cdot r=0\) by a fixed linear projection
in \(r\). The product
\[
 e^{\ii\pi R_1(z,r)}(T_Jh_{\al|X})(z)
                            \prod_j g_{j,\al}(r_j)
\]
is then a bounded family in \(\Sch(\R^{n+k})\). The difference from
its target value is \(O(\|\al-\astt\|)\) in each seminorm.
Integrating out \(z\) preserves these properties. Pairing
\eqref{eq:bound} with the Fourier transform of this test function
therefore replaces \(\Ph(-\cb+\ii S_0)U_A\) by
\(D_0^{\rm q}B_0^{k-1}\delta_0\) with error \(O_\hbar(S_0)\) on
this family. The result is independent of the extension. This is the
step in which a second vanishing angle type in the same tetrahedron
would invalidate the given tail argument.

\subsection{The first zero and the constant phase}
For \(\tau_b=\bu^2\) in the upper half-plane, differentiation of the
product in \cite[(158)]{AKnew} gives
\[
 D_0^{\rm q}=-2\pi\bu\,
  \frac{\prod_{j\ge1}(1-e^{2\pi\ii j\tau_b})}
       {\prod_{j\ge1}(1-e^{-2\pi\ii j/\tau_b})}.
\]
Dedekind's transformation \(\eta(-1/\tau_b)=\sqrt{-\ii\tau_b}\,\eta(\tau_b)\)
\cite[Section~23.18]{DLMF}, with the principal square root, gives
\begin{equation}\label{eq:firstzero}
 \frac{D_0^{\rm q}}{B_0}
 =\frac{\bu}{\ii\sqrt{-\ii\tau_b}}\,
       e^{-\ii\pi(\tau_b+\tau_b^{-1})/12}
 =e^{-\ii\pi(1+1/\hbar)/12}.
\end{equation}
The integral representation and one shift by \eqref{eq:unit} give the
continuation to the positive real axis. No differentiation of a product
on the unit circle is needed.

In the next two displays the primed charges are evaluated at \(\astt\).
At \(r=0\) the regular factors \eqref{eq:regular} have values
\[
 k_j^+=\frac{e^{-\ii\pi/12+\ii\mathfrak p(c'_j,b'_j)/\hbar}}{D_0^{\rm q}},
 \qquad k_j^-=-\overline{k_j^+}.
\]
The minus sign comes from the local coordinate \(-r\). Since
\(b'_j+c'_j=1/2\),
\(\pi/12+\mathfrak p(c'_j,b'_j)=\pi(b'_j-c'_j)/12\).
Substitution into \eqref{eq:firstzero} yields
\begin{equation}\label{eq:Qstar}
 D_0^{\rm q} B_0^{k-1}\prod_j k_j^{\eps_j}
   =e^{-\ii\pi/12+\ii Q_*/\hbar},\qquad
 Q_*=\frac{\pi}{12}\left(-1+\sum_j\eps_j(b'_j-c'_j)\right).
\end{equation}
Here \(k_j^{\eps_j}\) denotes the factor selected by the sign.
A double occurrence contributes twice to \(S_0\) and once to \(Q_*\).

Together with \eqref{eq:Yint} and Proposition~\ref{pr:fill} this proves
the following shape-space estimate.

\begin{prop}\label{pr:shape}
For fixed \(\hbar>0\), as \(\al\to\astt\) through positive shapes,
\begin{equation}\label{eq:shapelimit}
 \CalR_\hbar(\omega_Y(K)) Z_\hbar(Y,\al)
   =e^{-\ii\pi/12+\ii Q_*/\hbar}\J_X(\hbar,0)
      +O_{\hbar,Y,\astt}(\|\al-\astt\|).
\end{equation}
\end{prop}
% End of the shape-space estimate.

\section{Passing from shapes to weights}\label{sec:gauge}

We derive the level change directly from the integral to specify its
sign. Use the original cyclic order of Section~\ref{sec:lattice}
in \(Y\), with radian angles \(\theta,\theta',\theta''\).
By \eqref{eq:psi} and unitarity, the state on a tetrahedron is
\begin{equation}\label{eq:state}
 e^{\ii\pi/12-\ii\mathfrak p(\theta''/(2\pi),\theta'/(2\pi))/\hbar}
 g_\theta(q),\qquad
 g_\theta(q)=e^{\theta''q/\sqrt\hbar}
                       \Ph(q+\ii(\pi-\theta)/\beta).
\end{equation}
We use \(g_\theta\) also for the product.

\begin{lem}[Equal-weight variation]\label{lem:gauge}
Along a straight segment of positive shapes with constant edge weights
the zero-level function \(Z=Z_\hbar(Y,\al)\) satisfies
\begin{equation}\label{eq:dz}
 \dot Z=\frac{\ii}{4\pi\hbar}
   \sum_T\big[(\theta''-\pi/3)\dot\theta+
              (\pi/3-\theta)\dot\theta''\big]_T Z .
\end{equation}
If the endpoint change is generated by potentials \(\pi g_e\) in
\eqref{eq:potential}, from \(\al\) to \(\al^\sharp\), then
\begin{equation}\label{eq:gauge}
 Z(\al)=\exp\!\left(\frac{\ii\pi}{4\hbar}
      \sum_e g_e(\deg(e)/3-\omega_e/\pi)\right) Z(\al^\sharp).
\end{equation}
\end{lem}
\begin{proof}
The columns \((\dot\theta,-\dot\theta'')\) lie in the homogeneous
edge kernel. For \(Y\) this is the entire stationary relation.
Indeed its \(n_Y+1\) edge potentials have just the constant kernel
by Lemma~\ref{lem:parameters}. The edge rows are their symplectic
duals, and the image is Lagrangian. Differentiating Weyl invariance
at zero therefore gives
\[
 L_Y\bigl((-\dot\theta\ttop\partial_q
             -2\pi\ii(\dot\theta'')\ttop q)g_\theta\bigr)=0 .
\]
On the other hand
\[
 \dot g_\theta=
    (\dot\theta'')\ttop q\,g_\theta/\sqrt\hbar
    -\ii\dot\theta\ttop\partial_q g_\theta/\beta
    +\ii\dot\theta\ttop\theta''g_\theta/(\beta\sqrt\hbar).
\]
The first two terms cancel under \(L_Y\). Adding the derivative
of the scalar in \eqref{eq:state}, using
\(\theta+\theta'+\theta''=\pi\), gives \eqref{eq:dz}. This calculation
does not divide by \(Z\).

For an occurrence of edge \(e\) of type \(Z,Z',Z''\), respectively,
the contribution to \((\dot\theta,\dot\theta'')\) is \(\pi g_e\)
times \((0,-1),(-1,1),(1,0)\). Thus the logarithmic coefficient in
\eqref{eq:dz} contributed by an occurrence of angle \(\al_i\) is
\(-\ii\pi g_e(1/3-\al_i/\pi)/(4\hbar)\). The sum along each edge
is constant on the segment. Integrating proves \eqref{eq:gauge},
with the level convention of \cite[Definition~5 and Section~8]{AK}.
Adding one common constant to all \(g_e\) does not change the exponent,
since the six angles in one tetrahedron sum to \(2\pi\).
\end{proof}

\subsection{A fixed polynomial for all approaches}
Let \(I_0\) be the set of zero angle types of \(\astt\), with one index
per added tetrahedron. On the affine space of shapes with local sums
fixed, take
\[
 U(\al)=(\omega_Y(\al),\al_{I_0}).
\]
Choose a linear right inverse \(R_U\) of its linear part on the image,
with values in the tangent space of the local sums. Put
\[
 \al^\sharp=\astt+R_U\big(U(\al)-U(\astt)\big).
\]
This fixes all weights and all the selected angles. Each selected
coordinate of a positive \(\al\) is bounded by \(\omega_Y(K)\), so
\begin{equation}\label{eq:section}
       \|\al^\sharp-\astt\|\le c_Y\|\omega_Y-\tau\| .
\end{equation}
The unselected coordinates are strictly positive at the target.
Consequently \(\al^\sharp\) and the segment from \(\al\) to it are
positive for sufficiently small weight error, even if \(\al\) stays
far from \(\astt\).

Use a second fixed linear right inverse, now for the potential map in
Lemma~\ref{lem:gauge}, to write the change \(\al^\sharp-\al\) with
potentials \(\pi g_e(\al)\). This is possible because all equal-weight
directions were identified in that lemma. Each \(g_e\) is affine in
the angles and vanishes at \(\astt\). Define
\begin{equation}\label{eq:phi}
 \boxed{\displaystyle
 \varphi_Y(\al)=Q_*+\frac{\pi}{4}\sum_e
             g_e(\al)\left(\frac{\deg(e)}3-\frac{\omega_Y(e)}\pi\right).}
\end{equation}
This is a single real polynomial of degree at most two, independent of
\(\hbar\). Substituting \eqref{eq:gauge} into \eqref{eq:shapelimit} at
\(\al^\sharp\) and using \eqref{eq:section} proves \eqref{eq:res}.
No relative rate of approach has been prescribed.

\begin{rem}[What an uncorrected limit would require]\label{rem:phase}
Let \(\al(t)\to\astt\) through positive shapes. Apply the constant
potential change \(g_K=\gamma\), zero on all other edges, to obtain
\(\al_\gamma(t)\). For small \(|\gamma|\) this preserves positivity
near the target. It leaves each selected angle unchanged and alters
only the two types with a positive margin. Every weight agrees on
the two paths at each \(t\). By \eqref{eq:gauge},
\[
 Z_\hbar(Y,\al_\gamma(t))=
  \exp\!\left[-\frac{\ii\pi\gamma}{4\hbar}
   \left(\frac{\deg(K)}3-\frac{\omega_Y(K)}\pi\right)\right]
   Z_\hbar(Y,\al(t)).
\]
After multiplication by \(\CalR_\hbar\) the same comparison holds.
By Section~\ref{sec:saddle} both limits are nonzero at sufficiently
small fixed \(\hbar\), and their ratio tends to
\(e^{-\ii\pi\gamma\deg(K)/(12\hbar)}\), which need not be one.
The limiting shapes are different. Thus a weight-only limit of the
uncorrected complex number is stronger than a fixed-shape limit with
its own phase, or a limit in a specified level trivialization.
\end{rem}
% End of the gauge argument.

\section{Angular holonomy and the integration line}\label{sec:contour}

We now work on \(X\) in the chart \eqref{eq:Gv}, with all angles
in radians. Write \(\theta,\theta',\theta''\) for the cyclic columns
in this chart. Eliminate \(\theta'=\pi\one-\theta-\theta''\) from
the angle sums, writing the constants as \(\nu,\nu_\ell\) so that
\begin{equation}\label{eq:angular}
 A\theta+B\theta''=\nu+e_n\mu,\qquad
 a_\ell\theta+b_\ell\theta''=\nu_\ell+\lambda .
\end{equation}
In particular the uneliminated edge sums are \(2\pi\) and the
uneliminated peripheral sums vanish at completeness. Set
\[
 d=\pi\one-\theta,\qquad D_0=B^{-1}\nu-\Ga\pi\one,\qquad
 c_0=2v_0\ttop\pi\one+b_\ell B^{-1}\nu-\nu_\ell .
\]
These constants obey
\begin{equation}\label{eq:angular2}
 \Ga d+D_0=\theta''-\mu v_0,\qquad
 2v_0\ttop d-c_0=-\lambda+s\mu .
\end{equation}
For the second identity use \(a_\ell-b_\ell\Ga=2v_0\ttop\).

By \eqref{eq:T} and \eqref{eq:state} the cycled tensor \(T_Jh_\al\)
is \(C_\al g_\al\), where
\begin{align}
 g_\al(q)&=\prod_j e^{\theta''_j q_j/\sqrt\hbar}
                   \Ph(q_j+\ii d_j/\beta),\notag\\
 C_\al&=\exp\left(\frac{\ii\pi(n+|J|)}{12}
        -\frac{\ii}{\hbar}\sum_j
             \mathfrak p(\theta''_j/(2\pi),\theta'_j/(2\pi))\right).
                                                        \label{eq:Cal}
\end{align}
In particular the count of Fourier cycles is fixed throughout the
angle space. We next identify the contour on which the Fourier
coefficient of this state is evaluated.

\begin{prop}\label{pr:shift}
With \(k_0=4\pi\hbar\), put
\[
 \Theta_\al=\frac{d\ttop\Ga d+2d\ttop D_0+s\mu^2/2}{k_0},\qquad
 R_\al=\frac{C_\al e^{-\ii\Theta_\al}}
              {C_{\ac}e^{-\ii\Theta_{\ac}}}.
\]
The analytic extension of \(\J_X(\hbar,\cdot)\) to
\(\R+\ii I/\beta\) satisfies
\begin{equation}\label{eq:shift}
 Z_\hbar(X,\al)=R_\al\int_{\R+\ii\mu/\beta}
           \J_X(\hbar,z)\,e^{z\lambda/(2\sqrt\hbar)}\,\dd z .
\end{equation}
Here \(R_\al=e^{\ii\phi_X(\al)/\hbar}\) with \(\phi_X\) a real
polynomial of degree at most two. The integral is absolutely convergent.
\end{prop}
\begin{proof}
First use an angle vector with meridian value \(\mu\) to define the
following function locally near \(\Imag w=\mu\),
\begin{align}
 \mathcal N(\hbar,w)
 &=\frac{e^{\ii s w^2/(2k_0)}}{\beta^{n+1}\sqrt{\ddet}}
       \int_{\R^n+\ii d}
        \exp\left(\frac{-\ii t\ttop\Ga t+2t\ttop D_0
                    -\ii w(2v_0\ttop t-\ii c_0)}{k_0}\right)
                    \prod_j\Ph(t_j/\beta)\,\dd^n t .    \label{eq:N}
\end{align}
Substitute \(t=\beta q+\ii d,\ w=\beta x+\ii\mu\), including
\(e^{w\lambda/k_0}\). The exponent apart from the dilogarithms is,
by \eqref{eq:angular2},
\[
 -\ii\pi q\ttop\Ga q-2\pi\ii x v_0\ttop q+\ii\pi s x^2/2
       +(\theta'')\ttop q/\sqrt\hbar+\ii\Theta_\al .
\]
Since \(\beta^2=\pi k_0\), the Jacobian cancels \(n\) of the \(n+1\)
powers of \(\beta\). Proposition~\ref{pr:D} gives
\begin{equation}\label{eq:analyticJ}
 \J_{X,\al}(\hbar,x)=
 \kappa_X C_\al e^{-\ii\Theta_\al}\,\beta
            \mathcal N(\hbar,\beta x+\ii\mu)\,e^{(\beta x+\ii\mu)\lambda/k_0}.
\end{equation}

The angle space is relatively open and convex. Its meridian image is
an open interval containing zero, since the direction \(w_\ell\)
preserves the edge equations and changes the meridian by \(-2\).
At fixed \(\mu\), the segment between two allowed planes has a uniform
positive angle margin. The tails of \eqref{eq:Cal} on it decay
exponentially at both ends in every coordinate, by
\eqref{eq:reflect} and \eqref{eq:angular2}. All planes remain in the
pole-free strip, since \(0<d_j<\pi=\beta C\). Integrate the holomorphic
form over the boundary swept out by a large real box along this
segment. The side integrals tend to zero, locally uniformly in the
real part of \(w\). A small variation of \(\Imag w\) adds only a small
linear weight in \(q\). These estimates prove holomorphy locally and
independence of the chosen plane on that line. For nearby levels one
can vary the angles linearly in the \(w_\ell\) direction, with the same
margin. The same box argument then identifies the local definitions
on their overlap. This constructs \(\mathcal N\) on \(\R+\ii I\).

At completeness \(\mu=\lambda=0\), so \eqref{eq:analyticJ} gives
the extension
\[
 \J_X(\hbar,z)=\kappa_X C_{\ac}e^{-\ii\Theta_{\ac}}
                       \,\beta\mathcal N(\hbar,\beta z).
\]
Equations \eqref{eq:analyticJ} and \eqref{eq:Mdef} at inverse Fourier
parameter zero give \eqref{eq:shift}. The integrand on the stated
line is a translate of a Schwartz function times a scalar by
Proposition~\ref{pr:D}. The phases independent of the angles cancel
in \(R_\al\), giving the stated polynomial form.
\end{proof}

\begin{proof}[Proof of Corollary~\ref{cor:shift}, apart from the volume limit]
Use \(w=\beta z\) in \eqref{eq:shift} and take absolute values.
In \cite[Definitions~2.10 and~2.12]{Wong} take the tetrahedral
variable \(\mathsf t=-q\) before cycling, and reverse the Fourier
multipliers. The two constraints and \(x_0\)-term become those of
\eqref{eq:local}. Indeed \(v=\eps\mathsf t\), and the remaining
dynamical factor from \eqref{eq:fourier} is, up to a phase,
\[
  \frac{\exp(2\pi c\,\eps\mathsf t/\sqrt\hbar)}
  {\Ph\big(\eps(\mathsf t-\ii(\pi-2\pi a)/\beta)\big)^\eps}.
\]
This is precisely the corresponding factor there. All changes have
absolute Jacobian one. If both peripheral orientations are reversed
reflect \(w\). If only the meridian is reversed one can use
\(\overline{\mathfrak J_X(\hbar,\bar w)}\) on the reflected strip,
since the formula takes absolute values.
\end{proof}

\begin{rem}\label{rem:line}
If a second angle vector has peripheral values \((0,\lambda(\al))\),
the segment to it gives uniform Schwartz bounds for the integrand in
\eqref{eq:shift} on every intermediate horizontal line. Moving to the
real line is then justified, with AK linear parameter \(-\lambda/2\).
This includes all sufficiently small \(|\lambda|\), by varying the
complete point in the \(w_m\) direction. We do not infer such a real-line
identity for an arbitrary longitude value from strip holomorphy alone.
\end{rem}
% End of the shifted contour.

\section{The complete saddle and the volume}\label{sec:saddle}

Write \(L(t)=\Li(-e^t)\) on \(|\Imag t|<\pi\), with the branch real
on the real line. We need both a local leading term and a bound on all
of the integration plane. We give the estimates, in the scaling
\(\beta=2\pi\sqrt\hbar\), to keep track of the leading coefficient.
Compare \cite[Propositions~2.6 and~2.7]{WongKLV}.

\begin{lem}\label{lem:amplitude}
For \(0<\delta<\pi\), on \(|\Imag t|\le\pi-\delta\) and for
sufficiently small real \(\bu>0\),
\begin{equation}\label{eq:amp}
 \Ph(t/\beta)=e^{-\ii L(t)/(2\pi\hbar)}\,A_{\bu}(t),
 \qquad c_\delta^{-1}\le |A_{\bu}(t)|\le c_\delta .
\end{equation}
On compact subsets of the strip,
\begin{equation}\label{eq:amp0}
 A_{\bu}(t)\longrightarrow A_0(t)=
 \exp\left(\frac{\ii}{2\pi}
             \big[t\Log(1+e^t)+2L(t)\big]\right).
\end{equation}
\end{lem}
\begin{proof}
Put \(y=(1+\bu^2)t\), so \(t/\beta=y/(2\pi\bu)\) and
\(|\Imag y|\le\pi-\delta/2\). Suppose first \(\Real y\le0\).
Substitute \(w=\bu u\) in \eqref{eq:dilog}, using
\(\Imag u=\gamma\in(0,\pi/2)\). The exponent defining \(\Ph\) becomes
\[
 \int_{\R+\ii\gamma}
      \frac{e^{-\ii yu/\pi}}{4u\sinh u\,\sinh(\bu^2u)}\,\dd u .
\]
Here \(|e^{-\ii yu/\pi}|\le e^{(1-\delta/(2\pi))|\Real u|}\), and
\[
 |1/\sinh(\bu^2u)-1/(\bu^2u)|\le c\bu^2|u|.
\]
For the latter bound use the expansion at zero on a small disk and
the lower bound on \(|\Real(\bu^2u)|\) outside it on this line.
The integrated error is \(O_\delta(\bu^2)\). Closing upward along
\(\Imag u=\pi(N+1/2)\) gives for \(\Real y<0\)
\[
 \frac1{4\bu^2}\int_{\R+\ii\gamma}
     \frac{e^{-\ii yu/\pi}}{u^2\sinh u}\,\dd u
       =-\frac{\ii}{2\pi\bu^2}\sum_{j\ge1}\frac{(-1)^j e^{jy}}{j^2}
       =-\frac{\ii}{2\pi\bu^2}L(y).
\]
The integral bound extends this to \(\Real y=0\). On the other half
use \eqref{eq:reflect} and \(L(y)+L(-y)=-\pi^2/6-y^2/2\).
The quadratic and constant terms of order \(\bu^{-2}\) agree, leaving
only \(\ii\pi\bu^2/12\) in the exponent in addition to the error.
This argument uses the exponential identities directly, without
a global choice of a logarithm of \(\Ph\).

The resulting amplitude can be written
\[
 A_\bu(t)=\exp\left(-\frac{\ii}{2\pi\bu^2}
  \big[L((1+\bu^2)t)-(1+\bu^2)^2 L(t)\big]+O_\delta(\bu^2)\right).
\]
On the left half-strip \(L(t)\) and \(tL'(t)\) are bounded. On
the right half the same conclusion for the bracket divided by \(\bu^2\)
follows by reflection, since the quadratic terms cancel.
On compact subsets Taylor expansion using \(L'=-\Log(1+e^t)\)
gives \eqref{eq:amp0}.
\end{proof}

\subsection{Stationarity and the leading coefficient}
Work at \(\ac\), with \(\mu=\lambda=0\). Let \(z^{\rm c}\)
be the positive complete shapes, cycled as in \eqref{eq:Gv}. Set
\begin{equation}\label{eq:phase}
 \mathcal S(t)=-\tfrac{\ii}{2}t\ttop\Ga t+t\ttop D_0
                 -\ii\sum_j L(t_j),\qquad
 t^{\rm c}=-\Log z^{\rm c}+\ii\pi\one .
\end{equation}
The complete logarithmic equations are
\(A\Log z^{\rm c}+B\Log((z^{\rm c})'')=\ii\nu\).
Their imaginary parts are \eqref{eq:angular}, and their real parts
are the edge and meridional dilation equations at completeness.
Here the logarithms of the shapes are principal, with the sum of the
three cyclic logarithms equal to \(\ii\pi\). Since
\(1+e^{t^{\rm c}}=(z^{\rm c})''\), this gives
\[
 \nabla\mathcal S(t^{\rm c})=
   -\ii\Ga t^{\rm c}+D_0+\ii\Log(1+e^{t^{\rm c}})=0 .
\]
The point lies on the plane of \eqref{eq:N}.
On \(t=r+\ii d\) the real Hessian of \(\Real\mathcal S\) is diagonal
with entries
\begin{equation}\label{eq:strict}
       -\frac{e^{r_j}\sin d_j}{|1+e^{r_j+\ii d_j}|^2}<0 .
\end{equation}
Thus the maximum is unique. Moreover the Hermitian part of
\(-\mathcal S''(t^{\rm c})\) is positive definite. At the maximum,
\(\Ga d+D_0=\theta''\) gives
\[
 \Real\mathcal S(t^{\rm c})
  =\sum_j\left(\Imag\Li(1/z_j^{\rm c})
        +\log|1/z_j^{\rm c}|\arg(1-1/z_j^{\rm c})\right)
  =\sum_j\mathcal D(1/z_j^{\rm c})=-\Vol(M).
\]
Here \(\mathcal D\) is the Bloch--Wigner dilogarithm. We used inversion
and the ideal tetrahedron volume formula \cite{Zagier}.

\begin{prop}\label{pr:saddle}
With the square root continued from real positive definite matrices
within the cone of symmetric matrices with positive definite real part,
\begin{equation}\label{eq:leading}
 \J_X(\hbar,0)=
 \frac{\kappa_X C_{\ac}e^{-\ii\Theta_{\ac}}}{\sqrt{\ddet}}\,
 \frac{\prod_j A_0(t_j^{\rm c})}{\sqrt{\det(-\mathcal S''(t^{\rm c}))}}\,
 e^{\mathcal S(t^{\rm c})/(2\pi\hbar)}(1+o(1)).
\end{equation}
\end{prop}
\begin{proof}
Insert \eqref{eq:amp} into \eqref{eq:N} and \eqref{eq:analyticJ}
at zero. The plane is a positive distance from the strip boundary.
The measure is \(\beta^{-n}\dd^n r\) after removing the scalar phase
and the determinant factor. Write \(r^{\rm c}=\Real t^{\rm c}\).
On a sphere of small fixed radius \(R\) about \(r^{\rm c}\), the
real part drops by at least some \(\eta>0\). Along each ray, concavity
gives a drop of at least \(\eta\rho/R\) at any distance \(\rho\ge R\).
The global bound of Lemma~\ref{lem:amplitude} makes the outside integral
exponentially small relative to the maximum, even with the prefactor.

Inside the sphere use \(r-r^{\rm c}=\sqrt{2\pi\hbar}\,y\).
By \eqref{eq:strict} the rescaled integrands after division by the
critical exponential are dominated by a fixed integrable Gaussian.
Their pointwise limit is
\(\prod_j A_0(t_j^{\rm c})\exp(y\ttop\mathcal S''(t^{\rm c})y/2)\).
Complex Gaussian integration with the stated branch applies by analytic
continuation from the real positive definite cone. The scalar powers
satisfy \(\beta^{-n}(2\pi\hbar)^{n/2}(2\pi)^{n/2}=1\).
This proves \eqref{eq:leading}.
\end{proof}

\begin{proof}[Completion of the proofs]
The coefficient in \eqref{eq:leading} has constant nonzero modulus.
Thus \eqref{eq:vol} follows, including nonvanishing for all sufficiently
small \(\hbar>0\). The factor \(\beta^{-1}\) in
Corollary~\ref{cor:shift} does not change the logarithmic limit since
\(\hbar\log\beta\to0\). Propositions~\ref{pr:pull} and~\ref{pr:ford}
supply the ordered pair. Proposition~\ref{pr:D} and Fourier inversion
give \eqref{eq:exterior}. Proposition~\ref{pr:shape} and
\eqref{eq:phi} give \eqref{eq:res}. This proves
Theorem~\ref{th:main} and both corollaries.
\end{proof}
% End of the main proof.

\appendix
\section{A two-tetrahedron normalization check}\label{sec:example}

The following calculation tests both scales directly, without forming
\(D_X\). Take the figure-eight exterior with face slots and signs
\[
  (A,B,C,D)_+,\qquad(C,D,A,B)_- .
\]
Each tuple lists the faces opposite \(0,1,2,3\) in order, and equal
letters are paired by the increasing bijection. The marking in the
original cyclic coordinates is
\(a_m=(0,1),\ b_m=(1,1)\). For identification, the decorated signature
is \texttt{cPcbbbiht\_BaCB} in SnapPy 3.3.2 \cite{SnapPy} before ordering
the tetrahedra by \((1,2,0,3),(0,1,3,2)\). In the original software
labels the meridian row is \((1,0,0,0,0,-1)\). In the displayed slots
the corner sum of the folded fan is
\(\theta'_0+\theta'_1+\theta_0=\pi-\mu\).
The identities below depend only on the displayed table and row.

Use regular exterior charges, writing \(F_0,F_1\) for the positive
charged functions before the negative sign is applied. The two deltas
give \(B=D=A+C\), so the original integral is
\[
 Z_\hbar(X,\ac)=\int_{\R^2}
     e^{2\pi\ii(A^2-C^2)}F_0(A)\overline{F_1(C)}\,\dd A\,\dd C .
\]
In \(q=(-A,C)\) the phase of \(L_X\) is
\(\ii\pi(q_0^2-2q_1^2)\) in the exponential. Inserting \(W(tw_m)\)
and translating the state argument adds \(2\pi\ii t(q_0-q_1)\)
to this exponent. All \(t^2\) terms cancel. Integration in \(t\) gives
\begin{equation}\label{eq:figJ}
 \J_X(\hbar,0)=\int_{\R} F_0(A)\overline{F_1(-A)}\,\dd A .
\end{equation}

For the filling take
\[
 (A,B,C,D)_+,\qquad(C,D,A,E)_-,\qquad(F,F,B,E)_+ .
\]
The edge \(23\) of the last tetrahedron is the knot. At the target give
this tetrahedron charges \((0,b,c)\) with \(b+c=1/2\) and \(b,c>0\).
For example the edge incidence rows, grouped by the three cyclic
angle types in each tetrahedron, are
\[
 (100\ 011\ 011),\quad (012\ 201\ 100),\quad
 (110\ 010\ 011),\quad (000\ 000\ 100).
\]
Hence the target weights are \(2\pi,2\pi,2\pi,0\).
The three face deltas give \(B=D=0,\ C=-A\) with unit absolute
Jacobian. The remaining exponent is \(2\pi\ii(A+F)E\), and integration
in \(F\) gives \(\delta(E)\). For all positive charges \((a,b,c)\)
of the added tetrahedron, keeping the two exterior ones fixed, we get
the exact identity
\[
 \CalR_\hbar(2\pi a) Z_\hbar(Y,\al)=
 e^{-\ii\pi/12+\ii\mathfrak p(c,b)/\hbar}\J_X(\hbar,0).
\]
In particular put \(a=t\) and \(b=c=1/4-t/2\). Replacing \(b,c\) by
\(b-\gamma/2,c+\gamma/2\) changes the phase angle by
\(-\pi\gamma(1-6t)/(12\hbar)\), in agreement with
Remark~\ref{rem:phase}.

Finally let \(V=\Vol(M)=2\mathcal D(e^{\ii\pi/3})\). In
\eqref{eq:figJ}, using \eqref{eq:psi} and then
\(z=-A+\ii/(3\sqrt\hbar)\), we obtain
\[
 \J_X(\hbar,0)
 =\int_{\R+\ii/(3\sqrt\hbar)}\frac{\Ph(z)}{\Ph(-z)}\,\dd z
 =e^{\ii\pi/6-\ii\pi/(12\hbar)}
    \int_{\R+\ii/(3\sqrt\hbar)}e^{-\ii\pi z^2}\Ph(z)^2\,\dd z .
\]
With \(t=\beta z\) the phase is
\(\mathcal S_1(t)=-\ii(2L(t)+t^2/2)\). Its saddle on this line is
\(t_0=2\pi\ii/3\), with \(\mathcal S_1''(t_0)=-\sqrt3\).
Since \(\Real\Li(e^{-\ii\pi/3})=\pi^2/36\),
\(\mathcal S_1(t_0)=-V+\ii\pi^2/6\) and
\(A_0(t_0)^2=e^{-\ii\pi/6+V/\pi}\).
The phase factors cancel, and the one-dimensional version of the
argument of Proposition~\ref{pr:saddle} gives
\[
 \J_X(\hbar,0)=3^{-1/4}e^{V/\pi}e^{-V/(2\pi\hbar)}(1+o(1)).
\]
This coefficient is for the face normalization in \eqref{eq:Jdef}.
The coefficient for the radian variable carries the extra factor
\(\beta^{-1}\).
% End of the normalization check.

\medskip
\noindent\textbf{Acknowledgment.} OpenAI Codex and Claude assisted with
developing and checking the argument and preparing the manuscript.

\end{document}